\documentclass[lean]{preprint}
\usepackage{booktabs}
\usepackage{array}
\usepackage{longtable}
\usepackage{placeins}
\usetikzlibrary{positioning, arrows.meta, calc, fit, backgrounds}

\lstdefinelanguage{Lean4}[]{lean}{%
  morekeywords=[1]{where, deriving, partial, unsafe, opaque, macro, macro_rules, syntax, elab,
    termination_by, decreasing_by, nomatch, nofun, return, unless, mut, try, catch, finally},
  morekeywords=[2]{Sort},
  deletekeywords=[1]{fields},
  literate+=%
    {√}{{\color{symbolcolor}\ensuremath{\surd}}}1
    {*}{{\color{symbolcolor}\ensuremath{\ast}}}1
    {·}{{\color{symbolcolor}\ensuremath{\cdot}}}1
    {−}{{\ensuremath{-}}}1
    {–}{{--}}1
    {⁰}{{\ensuremath{^{0}}}}1
    {²}{{\ensuremath{^{2}}}}1
    {³}{{\ensuremath{^{3}}}}1
    {⁴}{{\ensuremath{^{4}}}}1
    {⁻}{{\ensuremath{^{-}}}}1
    {¹}{{\ensuremath{^{1}}}}1
    {ᵐ}{{\ensuremath{^{\mathrm{m}}}}}1
    {ˢ}{{\ensuremath{^{\mathrm{s}}}}}1
    {ᶜ}{{\ensuremath{^{\mathrm{c}}}}}1
    {ₙ}{{\ensuremath{_{n}}}}1
    {₀}{{\ensuremath{_{0}}}}1
    {∘}{{\color{symbolcolor}\ensuremath{\circ}}}1
    {∑}{{\color{symbolcolor}\ensuremath{\sum}}}1
    {⊤}{{\color{symbolcolor}\ensuremath{\top}}}1
    {∞}{{\ensuremath{\infty}}}1
    {≥}{{\color{symbolcolor}\ensuremath{\geq}}}1
    {ℓ}{{\ensuremath{\ell}}}1
    {⟪}{{\ensuremath{\langle\!\langle}}}1
    {⟫}{{\ensuremath{\rangle\!\rangle}}}1
}
\DeclareUrlCommand\leannameurl{}
\DeclareRobustCommand*{\leanname}[1]{\leannameurl{#1}}
\makeatletter
\def\leanlast@i#1.#2\relax{\ifx\relax#2\relax#1\else\leanlast@i#2\relax\fi}
\newcommand{\leanlink}[3]{\expandafter\def\csname leanurl@#1\endcsname{#3}%
  \expandafter\def\csname leanname@#1\endcsname{#2}%
  \expandafter\edef\csname leanlast@#1\endcsname{\expandafter\leanlast@i\detokenize{#2}.\relax}}
\leanlink{ex.assumption6}{profileBoundedMapping}{https://github.com/lean-dojo/BlowupZoo/blob/5fc473b5a8dddb4a254566e3237068ff90915bd2/NavierStokes/Nonuniqueness/Exact/Constants/Profile.lean\#L162-L169}
\leanlink{ex.assumption7}{eigenpairBoundedMapping}{https://github.com/lean-dojo/BlowupZoo/blob/5fc473b5a8dddb4a254566e3237068ff90915bd2/NavierStokes/Nonuniqueness/Exact/Constants/Eigenpair.lean\#L472-L477}
\leanlink{ex.bogdatum}{isLocalization_bogovskii}{https://github.com/lean-dojo/BlowupZoo/blob/5fc473b5a8dddb4a254566e3237068ff90915bd2/NavierStokes/Nonuniqueness/Exact/Localization/Decomposition.lean\#L491-L501}
\leanlink{ex.bogovskii}{Exact.exists_lerayHopfFamily_bogovskii}{https://github.com/lean-dojo/BlowupZoo/blob/5fc473b5a8dddb4a254566e3237068ff90915bd2/NavierStokes/Nonuniqueness/Exact/Leray/Family.lean\#L437-L463}
\leanlink{ex.eq465}{Residual.profile_residual_le}{https://github.com/lean-dojo/BlowupZoo/blob/5fc473b5a8dddb4a254566e3237068ff90915bd2/NavierStokes/Nonuniqueness/ExactCert/Residual/Energy.lean\#L225-L229}
\leanlink{ex.eq470}{November.compensation_nonneg}{https://github.com/lean-dojo/BlowupZoo/blob/5fc473b5a8dddb4a254566e3237068ff90915bd2/NavierStokes/Nonuniqueness/ExactCert/Compensation/Instance.lean\#L330-L335}
\leanlink{ex.eq471}{November.strain_compensation}{https://github.com/lean-dojo/BlowupZoo/blob/5fc473b5a8dddb4a254566e3237068ff90915bd2/NavierStokes/Nonuniqueness/ExactCert/Strain/InnerFinal.lean\#L98-L116}
\leanlink{ex.eq472}{November.compensation_le}{https://github.com/lean-dojo/BlowupZoo/blob/5fc473b5a8dddb4a254566e3237068ff90915bd2/NavierStokes/Nonuniqueness/ExactCert/Compensation/Instance.lean\#L337-L341}
\leanlink{ex.eq474}{November.even_capture_le}{https://github.com/lean-dojo/BlowupZoo/blob/5fc473b5a8dddb4a254566e3237068ff90915bd2/NavierStokes/Nonuniqueness/ExactCert/Capture/Final.lean\#L125-L133}
\leanlink{ex.eq475}{November.odd_capture_le}{https://github.com/lean-dojo/BlowupZoo/blob/5fc473b5a8dddb4a254566e3237068ff90915bd2/NavierStokes/Nonuniqueness/ExactCert/Capture/Final.lean\#L135-L140}
\leanlink{ex.eq476}{November.gram_errors_le}{https://github.com/lean-dojo/BlowupZoo/blob/5fc473b5a8dddb4a254566e3237068ff90915bd2/NavierStokes/Nonuniqueness/ExactCert/Capture/Final.lean\#L338-L349}
\leanlink{ex.fixedpoint}{IsLocalization.exists_fixedPoint_of_field}{https://github.com/lean-dojo/BlowupZoo/blob/5fc473b5a8dddb4a254566e3237068ff90915bd2/NavierStokes/Nonuniqueness/Exact/Leray/FixedPointAllModes.lean\#L155-L170}
\leanlink{ex.notps}{IsLocalization.not_isProdiSerrin_velocity}{https://github.com/lean-dojo/BlowupZoo/blob/5fc473b5a8dddb4a254566e3237068ff90915bd2/NavierStokes/Nonuniqueness/Exact/Leray/Family.lean\#L342-L356}
\leanlink{ex.prop1}{exists_profilePerturbation}{https://github.com/lean-dojo/BlowupZoo/blob/5fc473b5a8dddb4a254566e3237068ff90915bd2/NavierStokes/Nonuniqueness/Exact/Profile/ProfilePerturbation.lean\#L310-L378}
\leanlink{ex.prop3}{contDiff_smoothProfile}{https://github.com/lean-dojo/BlowupZoo/blob/5fc473b5a8dddb4a254566e3237068ff90915bd2/NavierStokes/Nonuniqueness/Exact/Regularity/Smoothness.lean\#L227-L240}
\leanlink{ex.prop4}{isLittleO_isBigO_smoothProfile_sub}{https://github.com/lean-dojo/BlowupZoo/blob/5fc473b5a8dddb4a254566e3237068ff90915bd2/NavierStokes/Nonuniqueness/Exact/Regularity/FarFieldAsymptotics.lean\#L305-L322}
\leanlink{ex.riesz}{exists_rieszDichotomy}{https://github.com/lean-dojo/BlowupZoo/blob/5fc473b5a8dddb4a254566e3237068ff90915bd2/NavierStokes/Nonuniqueness/Exact/Leray/RieszDichotomy.lean\#L571-L661}
\leanlink{lp.UnstableProfile}{UnstableProfile}{https://github.com/lean-dojo/PDEAtlas/blob/c11d50e04cce483dad4da0d43d70e4bbec6150da/PDE/Fluid/NavierStokes/Nonuniqueness/UnstableProfile.lean\#L77-L127}
\leanlink{lp.compact}{isCompactOperator_profileSemigroup_sub}{https://github.com/lean-dojo/PDEAtlas/blob/c11d50e04cce483dad4da0d43d70e4bbec6150da/PDE/Fluid/NavierStokes/Nonuniqueness/ProfileCoefficients.lean\#L112-L120}
\leanlink{lp.complete}{eigen_mem_closure_modes}{https://github.com/lean-dojo/PDEAtlas/blob/c11d50e04cce483dad4da0d43d70e4bbec6150da/PDE/Fluid/Stokes/Ball/EigenExpansion.lean\#L311-L520}
\leanlink{lp.det}{exists_eigenvalue_of_det_neg}{https://github.com/lean-dojo/PDEAtlas/blob/c11d50e04cce483dad4da0d43d70e4bbec6150da/PDE/Analysis/Operator/FiniteRankDeterminant.lean\#L740-L865}
\leanlink{lp.detbounds}{exists_kernel_of_det_neg}{https://github.com/lean-dojo/PDEAtlas/blob/c11d50e04cce483dad4da0d43d70e4bbec6150da/PDE/Analysis/Operator/FiniteRankDeterminant.lean\#L867-L937}
\leanlink{lp.exactquad}{integral_integral_sum_sq_mul_sin_eq_rule}{https://github.com/lean-dojo/PDEAtlas/blob/c11d50e04cce483dad4da0d43d70e4bbec6150da/PDE/Analysis/SpecialFunctions/Trigonometric/TrigPoly2.lean\#L1232-L1249}
\leanlink{lp.graph}{existsUnique_weighted_graph_solution}{https://github.com/lean-dojo/PDEAtlas/blob/c11d50e04cce483dad4da0d43d70e4bbec6150da/PDE/Fluid/NavierStokes/Selfsimilar/GraphWeighted.lean\#L374-L414}
\leanlink{lp.localized}{localizedDatum}{https://github.com/lean-dojo/PDEAtlas/blob/c11d50e04cce483dad4da0d43d70e4bbec6150da/PDE/Fluid/NavierStokes/Nonuniqueness/Localization.lean\#L261-L263}
\leanlink{lp.regularity}{contDiff_of_weak_profile}{https://github.com/lean-dojo/PDEAtlas/blob/c11d50e04cce483dad4da0d43d70e4bbec6150da/PDE/Fluid/NavierStokes/Stationary/ProfileSmoothness.lean\#L387-L407}
\leanlink{lp.schauder}{exists_isFixedPt_of_compact_embedding_on}{https://github.com/lean-dojo/PDEAtlas/blob/c11d50e04cce483dad4da0d43d70e4bbec6150da/PDE/Analysis/FixedPoint/Schauder.lean\#L141-L177}
\leanlink{lp.suitable}{suitableLerayHopf_of_classical}{https://github.com/lean-dojo/PDEAtlas/blob/c11d50e04cce483dad4da0d43d70e4bbec6150da/PDE/Fluid/NavierStokes/ClassicalEnergy/LerayHopf.lean\#L329-L348}
\leanlink{lp.tail}{tail_bound}{https://github.com/lean-dojo/PDEAtlas/blob/c11d50e04cce483dad4da0d43d70e4bbec6150da/PDE/Fluid/Stokes/Ball/TailBound.lean\#L585-L626}
\leanlink{ns.IsLerayHopf}{IsLerayHopf}{https://github.com/lean-dojo/BlowupZoo/blob/5fc473b5a8dddb4a254566e3237068ff90915bd2/NavierStokes/Nonuniqueness/LerayHopfFamily.lean\#L163-L211}
\leanlink{ns.IsSolution}{LerayHopf.IsSolution}{https://github.com/lean-dojo/BlowupZoo/blob/5fc473b5a8dddb4a254566e3237068ff90915bd2/NavierStokes/Nonuniqueness/Statement.lean\#L77-L106}
\leanlink{ns.IsSuitable}{LerayHopf.IsSuitable}{https://github.com/lean-dojo/BlowupZoo/blob/5fc473b5a8dddb4a254566e3237068ff90915bd2/NavierStokes/Nonuniqueness/Statement.lean\#L108-L129}
\leanlink{ns.Qmin}{publishedCompensation_quadForm_ge}{https://github.com/lean-dojo/BlowupZoo/blob/5fc473b5a8dddb4a254566e3237068ff90915bd2/NavierStokes/Nonuniqueness/Profile/CompensationMinimum.lean\#L1212-L1243}
\leanlink{ns.Theorem1}{NavierStokes.Nonuniqueness.LerayHopfFamily}{https://github.com/lean-dojo/BlowupZoo/blob/5fc473b5a8dddb4a254566e3237068ff90915bd2/NavierStokes/Nonuniqueness/LerayHopfFamily.lean\#L341-L370}
\leanlink{ns.angle}{angle_bound}{https://github.com/lean-dojo/BlowupZoo/blob/5fc473b5a8dddb4a254566e3237068ff90915bd2/NavierStokes/Nonuniqueness/Ball/SectorCapture.lean\#L507-L527}
\leanlink{ns.budget}{Frozen.budget}{https://github.com/lean-dojo/BlowupZoo/blob/5fc473b5a8dddb4a254566e3237068ff90915bd2/NavierStokes/Nonuniqueness/Profile/FrozenParameters.lean\#L215-L224}
\leanlink{ns.cand.div}{divergence_cartesianVelocity}{https://github.com/lean-dojo/BlowupZoo/blob/5fc473b5a8dddb4a254566e3237068ff90915bd2/NavierStokes/Nonuniqueness/Profile/CartesianReconstruction.lean\#L167-L184}
\leanlink{ns.cand.far}{hasSymbolDecay_cartesianVelocity_sub_farField}{https://github.com/lean-dojo/BlowupZoo/blob/5fc473b5a8dddb4a254566e3237068ff90915bd2/NavierStokes/Nonuniqueness/Profile/FarField.lean\#L253-L272}
\leanlink{ns.cand.wdiv}{distributionallyDivergenceFree_cartesianVelocity}{https://github.com/lean-dojo/BlowupZoo/blob/5fc473b5a8dddb4a254566e3237068ff90915bd2/NavierStokes/Nonuniqueness/Profile/WeakDivergence.lean\#L33-L43}
\leanlink{ns.capture.odd}{odd_capture_of_certificates}{https://github.com/lean-dojo/BlowupZoo/blob/5fc473b5a8dddb4a254566e3237068ff90915bd2/NavierStokes/Nonuniqueness/Ball/OddCapture.lean\#L167-L188}
\leanlink{ns.chal}{Statement}{https://github.com/lean-dojo/BlowupZoo/blob/5fc473b5a8dddb4a254566e3237068ff90915bd2/ComparatorChallenges/NavierStokesNonuniqueness.lean\#L169-L182}
\leanlink{ns.coercive}{profileForm_coercive}{https://github.com/lean-dojo/BlowupZoo/blob/5fc473b5a8dddb4a254566e3237068ff90915bd2/NavierStokes/Nonuniqueness/Correction/BallCorrection.lean\#L281-L319}
\leanlink{ns.comp}{frozen_fluid_compensation}{https://github.com/lean-dojo/BlowupZoo/blob/5fc473b5a8dddb4a254566e3237068ff90915bd2/NavierStokes/Nonuniqueness/Profile/FluidCompensation.lean\#L73-L131}
\leanlink{ns.detneg}{frozen_det_neg_of_ball}{https://github.com/lean-dojo/BlowupZoo/blob/5fc473b5a8dddb4a254566e3237068ff90915bd2/NavierStokes/Nonuniqueness/Eigenvalue/CoordinateField.lean\#L156-L170}
\leanlink{ns.distinct}{velocityL2Slice_one_eq_of_ae_eq}{https://github.com/lean-dojo/BlowupZoo/blob/5fc473b5a8dddb4a254566e3237068ff90915bd2/NavierStokes/Nonuniqueness/Statement/Distinct.lean\#L52-L99}
\leanlink{ns.enclosure}{exists_unstable_eigen_mem_Ioo}{https://github.com/lean-dojo/BlowupZoo/blob/5fc473b5a8dddb4a254566e3237068ff90915bd2/NavierStokes/Nonuniqueness/Eigenvalue/EigenvalueEnclosure.lean\#L80-L97}
\leanlink{ns.gbudget}{Frozen.gradient_budget}{https://github.com/lean-dojo/BlowupZoo/blob/5fc473b5a8dddb4a254566e3237068ff90915bd2/NavierStokes/Nonuniqueness/Profile/FrozenParameters.lean\#L226-L229}
\leanlink{ns.main}{NavierStokes.nonuniqueness}{https://github.com/lean-dojo/BlowupZoo/blob/5fc473b5a8dddb4a254566e3237068ff90915bd2/NavierStokes/Nonuniqueness.lean\#L245-L251}
\leanlink{ns.margin}{Frozen.determinant_margin_pos}{https://github.com/lean-dojo/BlowupZoo/blob/5fc473b5a8dddb4a254566e3237068ff90915bd2/NavierStokes/Nonuniqueness/Profile/FrozenParameters.lean\#L236-L243}
\leanlink{ns.nov.bounds}{numericalBounds}{https://github.com/lean-dojo/BlowupZoo/blob/5fc473b5a8dddb4a254566e3237068ff90915bd2/NavierStokes/Nonuniqueness/Exact/Candidates/Nonuniqueness.lean\#L102-L110}
\leanlink{ns.nov.printed}{NumericalBounds}{https://github.com/lean-dojo/BlowupZoo/blob/5fc473b5a8dddb4a254566e3237068ff90915bd2/NavierStokes/Nonuniqueness/Exact/Candidates/Printed.lean\#L106-L162}
\leanlink{ns.nov.thm1}{exists_lerayHopfFamily_bogovskii}{https://github.com/lean-dojo/BlowupZoo/blob/5fc473b5a8dddb4a254566e3237068ff90915bd2/NavierStokes/Nonuniqueness/Exact/Candidates/Nonuniqueness.lean\#L129-L151}
\leanlink{ns.nov.thm2}{exists_profileEigenpair}{https://github.com/lean-dojo/BlowupZoo/blob/5fc473b5a8dddb4a254566e3237068ff90915bd2/NavierStokes/Nonuniqueness/Exact/Candidates/Nonuniqueness.lean\#L112-L127}
\leanlink{ns.ofUnstable}{Statement.of_unstableProfile}{https://github.com/lean-dojo/BlowupZoo/blob/5fc473b5a8dddb4a254566e3237068ff90915bd2/NavierStokes/Nonuniqueness/Statement/OfUnstableProfile.lean\#L94-L153}
\leanlink{ns.ps}{LerayHopfFamily.not_isProdiSerrin}{https://github.com/lean-dojo/BlowupZoo/blob/5fc473b5a8dddb4a254566e3237068ff90915bd2/NavierStokes/Nonuniqueness/LerayHopfFamily.lean\#L461-L476}
\leanlink{ns.residual.eucl}{lintegral_sq_frozenStationaryResidual_le_cert}{https://github.com/lean-dojo/BlowupZoo/blob/5fc473b5a8dddb4a254566e3237068ff90915bd2/NavierStokes/Nonuniqueness/Profile/RefinedResidualEnergy.lean\#L185-L191}
\leanlink{ns.roots}{roots_of_rootEnclosureList}{https://github.com/lean-dojo/BlowupZoo/blob/5fc473b5a8dddb4a254566e3237068ff90915bd2/NavierStokes/Nonuniqueness/Ball/RootEnclosures.lean\#L135-L151}
\leanlink{ns.serrin}{prodiSerrinUniqueness}{https://github.com/lean-dojo/BlowupZoo/blob/5fc473b5a8dddb4a254566e3237068ff90915bd2/NavierStokes/Nonuniqueness/Exact/Uniqueness/ProdiSerrin.lean\#L215-L220}
\leanlink{ns.statement}{Statement}{https://github.com/lean-dojo/BlowupZoo/blob/5fc473b5a8dddb4a254566e3237068ff90915bd2/NavierStokes/Nonuniqueness/Statement.lean\#L135-L148}
\leanlink{ns.theorem2}{hasUnstableCorrection}{https://github.com/lean-dojo/BlowupZoo/blob/5fc473b5a8dddb4a254566e3237068ff90915bd2/NavierStokes/Nonuniqueness.lean\#L236-L243}
\leanlink{ns.thm1}{NavierStokes.Nonuniqueness.exists_lerayHopfFamily}{https://github.com/lean-dojo/BlowupZoo/blob/5fc473b5a8dddb4a254566e3237068ff90915bd2/NavierStokes/Nonuniqueness/LerayHopfFamily.lean\#L405-L415}
\leanlink{zoo.ode}{PowerODE.blowup}{https://github.com/lean-dojo/BlowupZoo/blob/5fc473b5a8dddb4a254566e3237068ff90915bd2/PowerODE/Blowup.lean\#L65-L74}
\leanlink{zoo.burgers}{Burgers.gradient_blowup}{https://github.com/lean-dojo/BlowupZoo/blob/5fc473b5a8dddb4a254566e3237068ff90915bd2/Burgers/Blowup.lean\#L73-L89}
\leanlink{zoo.precision}{tendsto_lastReach_div}{https://github.com/lean-dojo/BlowupZoo/blob/5fc473b5a8dddb4a254566e3237068ff90915bd2/NavierStokes/Precision/Sharp.lean\#L422-L425}
\leanlink{zoo.force}{exists_gapped_flow_force_not_gevrey}{https://github.com/lean-dojo/BlowupZoo/blob/5fc473b5a8dddb4a254566e3237068ff90915bd2/NavierStokes/Robustness/StageWindow.lean\#L756-L775}
\leanlink{ns.nov.statement}{Exact.November.nonuniqueness}{https://github.com/lean-dojo/BlowupZoo/blob/5fc473b5a8dddb4a254566e3237068ff90915bd2/NavierStokes/Nonuniqueness/Exact/Candidates/Nonuniqueness.lean\#L155-L166}
\leanlink{ns.nov.chal}{NavierStokes.Nonuniqueness.Exact.November.nonuniqueness}{https://github.com/lean-dojo/BlowupZoo/blob/5fc473b5a8dddb4a254566e3237068ff90915bd2/ComparatorChallenges/NavierStokesNonuniquenessNovember.lean\#L45-L49}
\leanlink{ns.nov.thm2s}{exists_profileEigenpair_sharp}{https://github.com/lean-dojo/BlowupZoo/blob/5fc473b5a8dddb4a254566e3237068ff90915bd2/NavierStokes/Nonuniqueness/Exact/Candidates/SharpBounds.lean\#L326-L346}
\leanlink{ns.exact.chal}{NavierStokes.nonuniqueness_exact}{https://github.com/lean-dojo/BlowupZoo/blob/5fc473b5a8dddb4a254566e3237068ff90915bd2/ComparatorChallenges/NavierStokesNonuniquenessExact.lean\#L290-L295}

\newcommand{\lnk}[2]{\ifcsname leanurl@#1\endcsname
  \expandafter\ifx\csname leanurl@#1\endcsname\@empty
    \textcolor{red}{#2 [link #1 missing]}\else
    \href{\csname leanurl@#1\endcsname}{#2}\fi
  \else\textcolor{red}{#2 [link #1 missing]}\fi}
\newcommand{\leanthm}[2]{\lnk{#1}{\leanname{#2}}%
  \ifcsname leanname@#1\endcsname
    \ifnum\pdfstrcmp{\expandafter\leanlast@i\detokenize{#2}.\relax}{\csname leanlast@#1\endcsname}=0
    \else\textcolor{red}{\,[now \expandafter\expandafter\expandafter\leanname
      \expandafter\expandafter\expandafter{\csname leanname@#1\endcsname}]}\fi
  \fi}
\makeatother

\newif\ifphaseBdone
\phaseBdonetrue
\newcommand{\pb}[1]{\ifphaseBdone#1\else\textcolor{blue}{#1}\fi}
\newcommand{\FBCommit}{5fc473b5a}
\newcommand{\LPCommit}{c11d50e04}
\newcommand{\SLCommit}{e3c3c6e4a}
\newcommand{\FLCommit}{977034049}
\newcommand{\LeanVersion}{\pb{v4.36.0}}
\newcommand{\nNSAppModules}{\pb{13,070}}
\newcommand{\nNSAltCalls}{\pb{24,903}}
\newcommand{\nNSAltCertModules}{\pb{3,481}}
\newcommand{\nNSCertModules}{\pb{7,549}}
\newcommand{\nNSCertHours}{\pb{about 613}}
\newcommand{\nNSCertCalls}{\pb{92,966}}
\newcommand{\nNSCertCega}{\pb{92,737}}
\newcommand{\nNSCertRest}{\pb{229}}
\newcommand{\nNSCertRestNum}{\pb{162}}
\newcommand{\nGrpResCalls}{\pb{1,536}}
\newcommand{\nGrpResModules}{\pb{411}}
\newcommand{\nGrpResHours}{\pb{13.1}}
\newcommand{\nGrpEigCalls}{\pb{7,252}}
\newcommand{\nGrpEigModules}{\pb{823}}
\newcommand{\nGrpEigHours}{\pb{33.6}}
\newcommand{\nGrpCompCalls}{\pb{5,677}}
\newcommand{\nGrpCompModules}{\pb{912}}
\newcommand{\nGrpCompHours}{\pb{45.2}}
\newcommand{\nGrpBallCalls}{\pb{1,200}}
\newcommand{\nGrpBallModules}{\pb{472}}
\newcommand{\nGrpBallHours}{\pb{8.1}}
\newcommand{\nGrpEvenCalls}{\pb{13,647}}
\newcommand{\nGrpEvenModules}{\pb{1,376}}
\newcommand{\nGrpEvenHours}{\pb{58.2}}
\newcommand{\nGrpOddCalls}{\pb{63,427}}
\newcommand{\nGrpOddModules}{\pb{3,887}}
\newcommand{\nGrpOddHours}{\pb{455.1}}
\newcommand{\nGrpArithCalls}{\pb{65}}
\newcommand{\nGrpArithModules}{\pb{4}}
\newcommand{\nGrpArithHours}{\pb{0.01}}
\newcommand{\nGrpAllModules}{\pb{7,885}}
\newcommand{\nGrpAllHours}{\pb{613.2}}
\newcommand{\nNSDataFiles}{\pb{7,650 Lean modules and 23 hexadecimal files}}
\newcommand{\nNSDataSize}{\pb{83.3\,MB}}
\newcommand{\nNSDataWords}{\pb{9,411,269}}
\newcommand{\nNSDataTables}{\pb{194}}
\newcommand{\nNSDataTablesSize}{\pb{160.0\,MB}}
\newcommand{\nNSLiteralFiles}{\pb{11,677}}
\newcommand{\nNSLiteralSize}{\pb{329.7\,MB}}
\newcommand{\nNSBuildTime}{\pb{about 671 hours}}

\theoremstyle{preprint}

\newcommand{\R}{\mathbb{R}}
\newcommand{\eu}{\mathrm{e}}

\newcommand{\dd}{\mathrm{d}}

\counterwithout{equation}{section}

\title[Formalizing Leray--Hopf Nonuniqueness]{Formalizing Leray--Hopf Nonuniqueness for the \\
  Unforced Navier--Stokes Equations}
\author[R. J. George, C. Yang, P. Song, T. Y. Hou, A. Anandkumar]{Robert Joseph George, Changhe Yang,
  Peicong Song, Thomas Y. Hou, Anima Anandkumar}

\authorinfo[R. J. George]{Computing and Mathematical Sciences, California Institute of Technology, Pasadena, CA, USA}{rgeorge@caltech.edu}
\authorinfo[C. Yang]{Applied and Computational Mathematics, California Institute of Technology, Pasadena, CA, USA}{cyang6@caltech.edu}
\authorinfo[P. Song]{Applied and Computational Mathematics, California Institute of Technology, Pasadena, CA, USA}{psong2@caltech.edu}
\authorinfo[T. Y. Hou]{Applied and Computational Mathematics, California Institute of Technology, Pasadena, CA, USA}{hou@cms.caltech.edu}
\authorinfo[A. Anandkumar]{Computing and Mathematical Sciences, California Institute of Technology, Pasadena, CA, USA}{anima@caltech.edu}

\firstpage{1}

\begin{abstract}
Hou, Wang and Yang gave a computer-assisted proof that suitable Leray--Hopf solutions of the
unforced three-dimensional Navier--Stokes equations are not unique: infinitely many of them share
one compactly supported initial datum. We formalize their proof in Lean~4, including the
construction of an exact self-similar profile and unstable eigenpair, the analytic estimates,
and over 117,000 numerical certificate checks in Lean's kernel without trusting the compiler
or runtime. The formalization also yields three modifications of the argument: an $L^2$
remainder at infinity that, with the other profile hypotheses, replaces the pointwise decay estimate in
the localization step, an explicit divergence-free cutoff for homogeneous far fields, and a finite-rank determinant
criterion for spectral instability that avoids the second fixed-point construction of an
unstable eigenpair. The numerical proofs use exact integration identities, rigorous residual estimates and
certified spectral bounds. The numerical verification uses exact symbolic and rational arithmetic in SymLean and verified floating-point and interval arithmetic at configurable precision in FloatLib.
Motivated by recent advances in AI-assisted mathematics, we release BlowupZoo, PDEAtlas
and SymLean as open-source libraries for studying singularity formation and nonuniqueness
in the spirit of the Polymath projects.
\end{abstract}

\support{R.~J.~George acknowledges support from Harmonic AI, DARPA expMath, the Renaissance Philanthropy AI for Math Fund supported by XTX Markets,
and NSF AIMing Award 2522494. A.~Anandkumar acknowledges support from the Bren endowed
chair, DARPA expMath, ONR MURI N00014-18-1-2624, and the Schmidt Sciences AI2050
Senior Fellowship program. T.~Y.~Hou, C.~Yang and P.~Song acknowledge support from NSF grants
DMS-2205590, DMS-2512878 and DMS-2508463, the Choi Family Gift Fund and the Mike Yan Gift Fund.}
\AtBeginBibliography{\setlength{\bibitemsep}{3pt}\raggedright\emergencystretch=1em}

\hypersetup{pdftitle={Formalizing Leray-Hopf Nonuniqueness for the Unforced Navier-Stokes Equations},
  pdfauthor={Robert Joseph George, Changhe Yang, Peicong Song, Thomas Y. Hou, Anima Anandkumar}}

\begin{document}
\section{Introduction}\label{sec:intro}

The three-dimensional incompressible Navier--Stokes equations are
\begin{equation}\label{eq:ns}
  \partial_tu+(u\cdot\nabla)u-\Delta u+\nabla p=0,\qquad \operatorname{div}u=0,\qquad
  u(0,\cdot)=u_{\mathrm{in}},
\end{equation}
on $\R^3$, where $u$ is the velocity, $p$ is the pressure, and the viscosity has been normalized
to one. Leray proved in 1934 that these equations admit global finite-energy weak solutions for
appropriate divergence-free initial data\,\cite{leray1934}, and Hopf subsequently developed the theory on
bounded domains\,\cite{hopf1951}. Such solutions satisfy a global energy inequality, but the existence
theorem does not assert uniqueness. As Leray observed, the question is whether two solutions in this
class can have the same initial datum\,\cite[p.~195]{leray1934}.

Uniqueness is known under additional integrability assumptions. In particular, the Prodi--Serrin
conditions $u\in L^s_tL^q_x$, $3/q+2/s\le1$ with $3<q<\infty$, and the endpoint condition
$u\in L^\infty_tL^3_x$, imply uniqueness within the Leray--Hopf class
\cite{prodi1959,serrin1963,escauriaza2003}. The energy inequality alone does not give this regularity. Convex integration has established nonuniqueness for the Navier--Stokes
equations in classes of distributional solutions beyond the Leray--Hopf
framework, without imposing the global energy inequality and the associated
bound on viscous dissipation. Buckmaster and Vicol constructed nonunique
finite-energy weak solutions of the unforced equations on the
three-dimensional torus\,\cite{buckmaster2019nonuniqueness}.
Buckmaster, Colombo and Vicol subsequently constructed weak solutions that
connect prescribed smooth flows and are smooth away from a temporal
singular set of Hausdorff dimension strictly less than
one\,\cite{buckmaster2022wild}. Cheskidov and Luo established sharp
nonuniqueness in $L^p_tL^\infty_x$ for $1\le p<2$ on periodic domains
of dimension at least two\,\cite{cheskidov2022sharp}, and in
$C_tL^q_x$ for $1\le q<2$ in two dimensions\,\cite{cheskidov2023critical}.

Within the Leray--Hopf class, Albritton, Bru\'e and Colombo obtained
nonuniqueness of suitable solutions in the presence of an external
force\,\cite{albritton2022nonuniqueness}. For the unforced equations,
Jia and \v{S}ver\'ak introduced a self-similar approach that reduces
nonuniqueness to spectral instability of a
profile\,\cite{jia2014local,jia2015illposed}. Guillod and \v{S}ver\'ak
gave numerical evidence for this instability\,\cite{guillod2023numerical}.
What remained was to construct a profile and prove its instability rigorously.

Hou, Wang and Yang resolved this difficulty by a computer-assisted proof
\cite{hou2025nonuniqueness}. They constructed infinitely many suitable Leray--Hopf solutions of the
\emph{unforced} equations with the same compactly supported initial datum. The datum is smooth away
from the origin, where it behaves like $|x|^{-1}$, so it belongs to $L^q(\R^3)$ for $1\le q<3$ but
not to the critical space $L^3$.
The solutions are smooth for positive times and satisfy bounds in $L^s_tL^q_x$ up to, but not including, the Prodi--Serrin threshold. Theorem~\ref{thm:hwy} gives the precise statement.\footnote{We cite arXiv:2509.25116v3 of Hou, Wang and Yang as
\cite{hou2025nonuniqueness}. Equation numbers with a decimal point, such as (4.65), and results
numbered without a section, such as Lemma~2, are theirs; our displays are numbered (1), (2),
\dots{} and our results carry a section number. Our formal proof follows that version, with the code
and data accompanying their proof\,\cite{hou2026codeNov}. The
alternative proof of instability, in Section~\ref{sec:ns-det}, uses its own inputs: a candidate and
data of theirs\,\cite{hou2026code}, and data that we computed from them.}

Two further constructions of nonunique Leray--Hopf solutions have since appeared.
Hou, Qin, Song and Zhang proved nonuniqueness through a viscous cascade\,\cite{hou2026cascade}. Buckmaster, Coiculescu and Li use Floquet
theory to establish the spectral instability of a time-periodic, discretely
self-similar vortex ring profile\,\cite{buckmaster2026unforced}, whereas the proof in \cite{hou2025nonuniqueness} uses a stationary profile in similarity variables and its unstable eigenpair.

Alongside these nonuniqueness results, there has been substantial progress on
finite-time blowup. OpenAI reported finite-time blowup for the three-dimensional
Navier--Stokes equations with smooth forcing and for the unforced three-dimensional
Euler equations, together with Lean formalizations\,\cite{openai2026navierstokes,openai2026euler}.
Alp\"oge and Buckmaster have since announced a computer-assisted proof of finite-time
blowup for the unforced Navier--Stokes equations from smooth initial data\,
\cite{alpoge2026unforcedNS}; the numerical certificate and its verification
have yet to be released.

Blowup and nonuniqueness are distinct problems. In finite-time blowup, a solution
starting from smooth data develops a singularity, whereas the nonunique solutions
considered here emerge from a common singular datum and are smooth for positive times.
Weak--strong uniqueness rules out branching within the Leray--Hopf class for as long as
a strong solution exists, but the results above do not establish an implication from
one phenomenon to the other. With recent advances in AI-assisted mathematics, we would like to
understand which hypotheses in these constructions are essential and which
arguments can be carried over to other equations. This is one of the motivations
behind BlowupZoo.

Our formalization of \cite{hou2025nonuniqueness} uses Lean~4\,\cite{demoura2021lean4},
Mathlib\,\cite{mathlib2020} and the original numerical data. The main results are the
nonuniqueness theorem, including its assertion concerning the Prodi--Serrin condition
(Theorem~\ref{thm:hwy}), and the existence of an exact self-similar profile with an
unstable eigenpair (Theorem~\ref{thm:hwy2}). The numerical inequalities are proved for
the functions defined by the published coefficients. Theorem~\ref{thm:unstable}, on the
other hand, gives nonuniqueness from any profile satisfying the stated regularity,
far-field and spectral hypotheses.

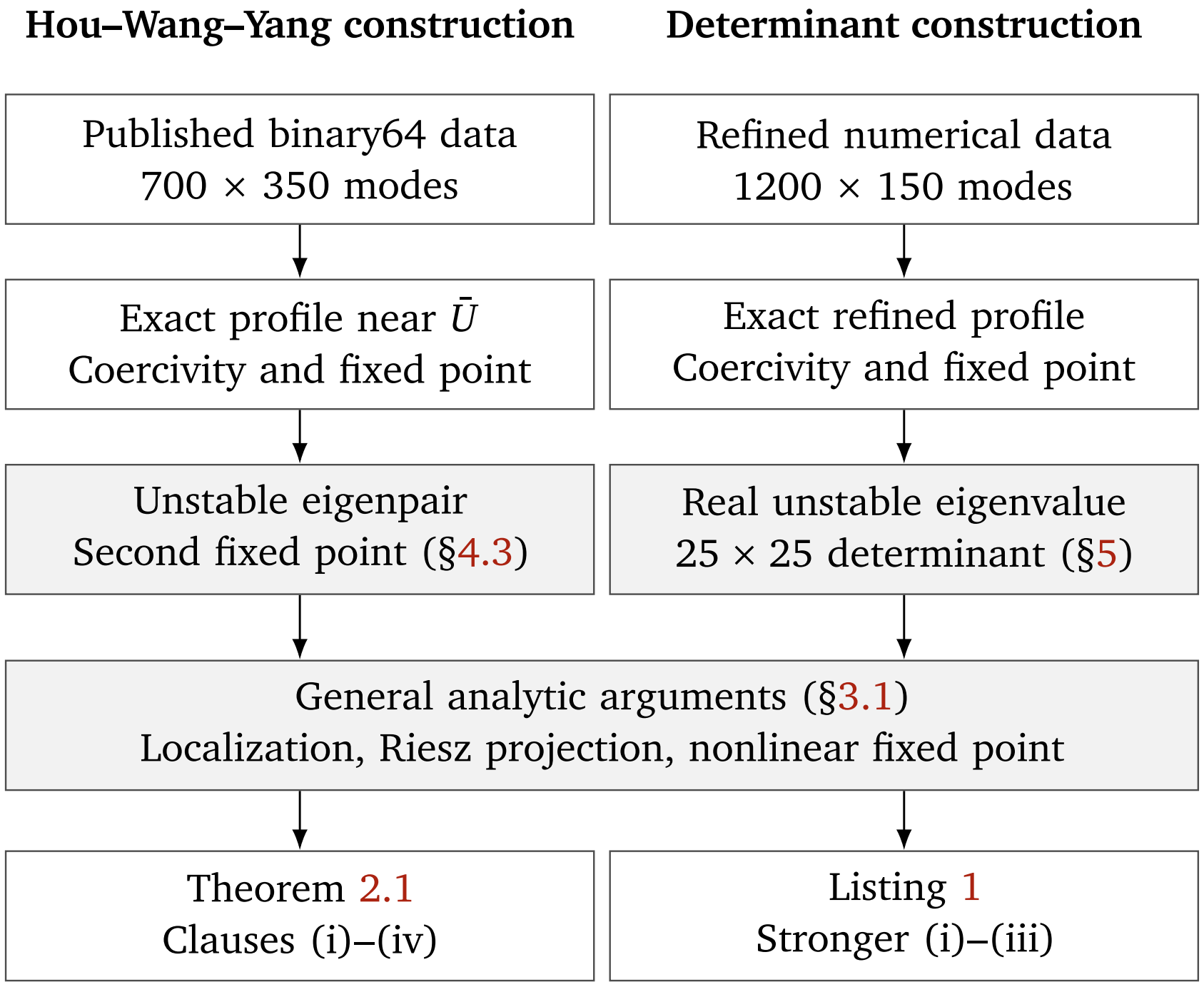
\begin{figure}[tbp]
  \centering
  \begin{tikzpicture}[
  >=Latex, font=\small, node distance=5mm,
  route/.style={
    draw=black!70, line width=.45pt,
    align=center, text width=5.1cm,
    inner xsep=5pt, inner ysep=4pt,
    minimum height=12mm
  },
  arrow/.style={->,line width=.55pt},
  shared/.style={route,fill=black!5,text width=10.7cm}
]

\node[font=\small\bfseries,anchor=base]
  (headL) at (-2.8,0) {Hou--Wang--Yang construction};
\node[font=\small\bfseries,anchor=base]
  (headR) at (2.8,0) {Determinant construction};

\node[route,below=3mm of headL]
  (dataL) {Published binary64 data\\$700\times350$ modes};
\node[route]
  (dataR) at (headR.center |- dataL.center)
  {Refined numerical data\\$1200\times150$ modes};

\node[route,below=of dataL]
  (profL) {Exact profile near $\bar U$\\Coercivity and fixed point};
\node[route]
  (profR) at (headR.center |- profL.center)
  {Exact refined profile\\Coercivity and fixed point};

\node[route,below=of profL,fill=black!5]
  (eigL) {Unstable eigenpair\\Second fixed point (\S\ref{sec:ns-exact})};
\node[route,fill=black!5]
  (eigR) at (headR.center |- eigL.center)
  {Real unstable eigenvalue\\$25\times25$ determinant (\S\ref{sec:ns-det})};

\coordinate (mid) at ($(eigL.south)!.5!(eigR.south)$);

\node[shared,below=6mm of mid]
  (anal) {General analytic arguments (\S\ref{sec:ns-unstable})\\
  Localization, Riesz projection, nonlinear fixed point};

\node[route,anchor=north]
  (outL) at ($(anal.south)+(-2.8,-.55)$)
  {Theorem~\ref{thm:hwy}\\Clauses (i)--(iv)};
\node[route,anchor=north]
  (outR) at ($(anal.south)+(2.8,-.55)$)
  {Listing~\ref{lst:hwy}\\Stronger (i)--(iii)};

\draw[arrow] (dataL.south)--(profL.north);
\draw[arrow] (profL.south)--(eigL.north);
\draw[arrow] (dataR.south)--(profR.north);
\draw[arrow] (profR.south)--(eigR.north);

\draw[arrow] (eigL.south)--(eigL.south |- anal.north);
\draw[arrow] (eigR.south)--(eigR.south |- anal.north);
\draw[arrow] (outL.north |- anal.south)--(outL.north);
\draw[arrow] (outR.north |- anal.south)--(outR.north);

\end{tikzpicture}
  \caption{Two routes from numerical data to nonuniqueness. Both establish the independent
  statement of Listing~\ref{lst:hwy}; the original construction also proves all four clauses
  of Theorem~\ref{thm:hwy} in its final declaration.}
  \label{fig:roadmap}
\end{figure}

In the original proof, two fixed-point arguments give the exact profile and its unstable
eigenpair, respectively. For nonuniqueness, however, it suffices to establish the existence
of a real unstable eigenvalue. In Section~\ref{sec:ns-det} we give a finite-rank determinant
criterion (Proposition~\ref{prop:det}) using the coercivity estimates and approximate solutions
of linear equations that already occur in the original argument. For a separately refined
candidate, a sign test for a $25\times25$ determinant establishes instability without a
second nonlinear fixed point or an enclosure of the unstable eigenfunction. The two
constructions are summarized in Figure~\ref{fig:roadmap}.

The formalization also simplifies the analytic argument. A suitable $L^2$ remainder
at infinity suffices in place of the pointwise decay rate in
\cite[Proposition~4]{hou2025nonuniqueness}, under the other profile hypotheses. For
homogeneous far fields, \eqref{eq:localized} gives an explicit divergence-free cutoff.
In the numerical construction, exact integration identities turn residual and matrix estimates
into finite sums. We bound these sums with integer and rational certificates, including
certified enclosures of the first omitted eigenvalues of the finite-dimensional Stokes
matrix problems. Section~\ref{sec:numerics} describes the numerical methods and the
certified arithmetic in SymLean and FloatLib, including how the precision can be chosen
independently of the analytic bounds.

PDEAtlas\,\cite{leanpde2026artifact} is a library
of partial differential equations and functional analysis in Lean, following
Chapters~2--12 of Evans's textbook\,\cite{evans2010pde}, with further developments
in incompressible fluid mechanics. SymLean\,\cite{symlean2026artifact} provides
symbolic computation, while FloatLib\,\cite{floatlib2026} provides verified
floating-point and interval arithmetic at arbitrary precision. Both constructions
in this paper are formalized in BlowupZoo\,\cite{fluidblowup2026artifact}, in the
libraries \texttt{NavierStokesNonuniquenessExact} and
\texttt{NavierStokesNonuniqueness}.\footnote{The declaration links point to the
verified commits: BlowupZoo \texttt{\FBCommit}, PDEAtlas \texttt{\LPCommit},
SymLean \texttt{\SLCommit} and FloatLib \texttt{\FLCommit}, using Lean and
Mathlib \LeanVersion. All four libraries are open source and are developed on their main branches.} In the default build, Lean's kernel
checks every numerical certificate, and the main theorems rely only on its three standard
axioms: \texttt{propext}, \texttt{Classical.choice} and \texttt{Quot.sound}.
Section~\ref{sec:polymath} discusses how these libraries can be used to compare
arguments for other equations.

\subsection{Related formalizations and certified computation}\label{sec:related}

Early examples of formal verification of computer-assisted proofs include Gonthier's formalization of the Four Color Theorem\,
\cite{gonthier2008fourcolor} and the Flyspeck proof of the Kepler conjecture,
which used interval methods to verify numerical inequalities\,
\cite{hales2017flyspeck,solovyev2013nonlinear}. More closely related to our
work is Tucker's computer-assisted proof for the Lorenz attractor\,
\cite{tucker2002lorenz} and Immler's subsequent formal verification of its
computations\,\cite{immler2018lorenz}. The foundations for rigorous numerical
computation in proof assistants include interval methods in Coq/Rocq\,
\cite{melquiond2008bounds,mahboubi2019integrals}, the floating-point arithmetic
library Flocq\,\cite{boldo2011flocq}, and more recent developments in Lean\,
\cite{irving2024interval,leancert2026}.

Formal work on PDEs includes Boldo et al.'s verification of a solver for the wave equation in C and Coq\,\cite{boldo2013wave}. Recent developments in Lean include
De Giorgi--Nash--Moser theory\,\cite{armstrong2026degiorgi}, existence of
Leray--Hopf solutions\,\cite{uda2026lerayhopf,wang2026galerkin}, partial
regularity in the sense of Caffarelli, Kohn and Nirenberg\,
\cite{caffarelli1982,armstrong2026ckn}, and uniqueness criteria\,
\cite{armstrong2026ess}. Alongside the formalizations of forced Navier--Stokes
and unforced Euler discussed above, BlowupZoo also includes the formalizations
of Alp\"oge and Buckmaster's blowup results for the forced Euler and Boussinesq
equations\,\cite{alpoge2026fluidlean}. We refer to
\cite{constantin2026analyticforcing,hou2026siamforcing} for discussions of the
role of forcing in the Navier--Stokes Millennium Prize problem.

Closely related are Coiculescu's computer-assisted
formalization of nonuniqueness for the unforced two-dimensional Euler
equations\,\cite{coiculescu2026euler,coiculescu2026eulerII} and Choi's
formalization of nonuniqueness for two-dimensional Euler flow with unbounded
vorticity\,\cite{choi2026euler}. Buckmaster, Coiculescu and Li have also
released Lean sources proving the theorem in their manuscript giving two distinct solutions,
with a formalization following their original proof forthcoming\,
\cite{buckmaster2026unforced}. For a discussion of how formal statements can differ from the mathematical theorems they
are intended to express, see \cite{bastounis2026lost}.

\section{The nonuniqueness theorem and its formal statement}\label{sec:statement}

Let $T>0$ and $u_{\mathrm{in}}\in L^2_\sigma(\R^3)$, the space of square-integrable
divergence-free vector fields. Following \cite[Definition~1]{hou2025nonuniqueness}, a
Leray--Hopf solution has a measurable velocity and weak spatial gradient with
\[
  u\in L^\infty_{\mathrm{loc}}([0,T);L^2(\R^3)),\qquad
  \nabla u\in L^2_{\mathrm{loc}}([0,T);L^2(\R^3)),
\]
and $\operatorname{div}u(t,\cdot)=0$ for almost every $t$. For every smooth,
compactly supported, divergence-free test field $v$ on $(-\infty,T)\times\R^3$,
\[
\begin{aligned}
  &\int_0^T\int_{\R^3}\bigl(-u\cdot\partial_t v+\nabla u:\nabla v
    +((u\cdot\nabla)u)\cdot v\bigr)\,\dd x\,\dd t\\
  &\qquad=\int_{\R^3}u_{\mathrm{in}}(x)\cdot v(0,x)\,\dd x.
\end{aligned}
\]
The global energy
inequality is required at every $t\in[0,T)$:
\[
  \frac12\|u(t)\|_{L^2}^2+\int_0^t\|\nabla u(s)\|_{L^2}^2\,\dd s
  \le\frac12\|u_{\mathrm{in}}\|_{L^2}^2.
\]
These conditions are formalized in \leanthm{ns.IsLerayHopf}{IsLerayHopf}. For suitability (\cite[Remark~1]{hou2025nonuniqueness}), there must also be a pressure
$p\in L^{3/2}_{\mathrm{loc}}((0,T)\times\R^3)$ such that \eqref{eq:ns} holds in
distributions on the open time interval and the local energy inequality holds. In
its tested form, for every nonnegative $\phi\in C_c^\infty((0,T)\times\R^3)$,
\[
\begin{aligned}
  \int_0^T\int_{\R^3}|\nabla u|^2\phi\,\dd x\,\dd t
  \le \int_0^T\int_{\R^3}\bigg(
    &\frac{|u|^2}{2}(\partial_t\phi+\Delta\phi)\\
    &+\left(\frac{|u|^2}{2}+p\right)u\cdot\nabla\phi
  \bigg)\,\dd x\,\dd t.
\end{aligned}
\]
We use the predicate \leanthm{ns.IsSuitable}{LerayHopf.IsSuitable}.
Nonuniqueness in this class means that two velocities with the same initial datum
differ on a set of positive space--time measure; changing a representative on a null
set does not produce a new solution. The following is the main theorem of
\cite{hou2025nonuniqueness} in the form we prove it.\footnote{The namespace
\leanname{Exact.November} refers to the code and data used for the original
construction\,\cite{hou2026codeNov}, as opposed to the earlier data\,\cite{hou2026code}
used in the alternative construction.}

\begin{theorem}[Hou, Wang and Yang {\cite[Theorem~1]{hou2025nonuniqueness}}, formal version]\label{thm:hwy}
There is a divergence-free $u_{\mathrm{in}}\colon\R^3\to\R^3$
with compact support, smooth on $\R^3\setminus\{0\}$ and in
$L^q(\R^3)$ for every $q\in[1,3)$, and there are suitable
Leray--Hopf solutions $u_n$ of \eqref{eq:ns} on $[0,1)$ with
datum $u_{\mathrm{in}}$, one for each $n\in\mathbb N$, such that
(i)~$u_m$ and $u_n$ differ on a set of positive measure in
$[0,1]\times\R^3$ whenever $m\ne n$,
(ii)~every $u_n$ is smooth on $(0,1]\times\R^3$, one-sided at $t=1$,
(iii)~for all real $q\ge2$ and $s\ge1$ with $3/q+2/s>1$, the mixed
norm $\|u_n\|_{L^s([0,1];L^q)}$ is finite, and
(iv)~no $u_n$ satisfies the Prodi--Serrin condition on any interval
$[0,T)$ with $T>0$, that is, the condition
$u_n\in L^s_{\mathrm{loc}}([0,T);L^q)$ for some $3<q<\infty$
and $2<s<\infty$ with $3/q+2/s\le1$
(\leanthm{ns.nov.thm1}{exists_lerayHopfFamily_bogovskii}).
\end{theorem}

The solutions have finite energy and are smooth for positive times, but their
integrability near $t=0$ lies on the supercritical side of the Prodi--Serrin
threshold. Indeed, under the Navier--Stokes scaling
$u_\lambda(t,x)=\lambda u(\lambda^2t,\lambda x)$, $\lambda>0$,
\[
 \|u_\lambda\|_{L^s((0,\lambda^{-2}T);L^q)}
 =\lambda^{1-2/s-3/q}\|u\|_{L^s((0,T);L^q)}.
\]
Thus $3/q+2/s=1$ is the scale-invariant threshold. Clause~(iii) gives integrability
arbitrarily close to it, while clause~(iv) excludes the Prodi--Serrin range specified
in the theorem. The latter follows in the original construction from a lower bound
on $\|u_n(t)\|_{L^q}$ as $t\downarrow0$ (Section~\ref{sec:ns-unstable}).

\subsection{The formal statement}

Listing~\ref{lst:hwy} is the independent statement we wrote from Definition~1,
Remark~1 and Theorem~1 of \cite{hou2025nonuniqueness}, importing only Mathlib and
fixing the statement separately from the proof. The proposition appears in the
independent file (\leanthm{ns.chal}{Statement}) and the library
(\leanthm{ns.statement}{Statement}).

\begin{lstlisting}[language=Lean4, float=htbp, label={lst:hwy},
  caption={The independent statement
  \leanname{NavierStokes.Nonuniqueness.Statement}, corresponding
  to Theorem~\ref{thm:hwy} without clause~(iv), with the additional
  requirements described in this subsection.
  Here $\R{\ge}0\infty$ denotes $\lbrack0,\infty\rbrack$,
  \leanname{eLpNorm} is the extended-valued $L^p$ norm,
  $G$ is the weak gradient, and \leanname{uncurry} pairs $(t,x)$.}]
def Statement : Prop :=
  ∃ u₀ : ℝ³ → ℝ³, HasCompactSupport u₀ ∧ LerayHopf.IsDivergenceFree u₀ ∧
    ContDiffOn ℝ ∞ u₀ {0}ᶜ ∧ (∀ q : ℝ≥0∞, q < 3 → MemLp u₀ q) ∧
    ∃ (u : ℕ → ℝ → ℝ³ → ℝ³) (p : ℕ → ℝ → ℝ³ → ℝ) (G : ℕ → ℝ → ℝ³ → Fin 3 → ℝ³),
      (∀ n, LerayHopf.IsSolution 1 u₀ (u n) (G n) ∧        -- Definition 1
        LerayHopf.IsSuitable 1 (u n) (p n) (G n) ∧          -- Remark 1
        ContDiffOn ℝ ∞ (uncurry (u n)) (Ioc 0 1 ×ˢ univ) ∧  -- smooth on (0,1] × ℝ³
        ∀ q s : ℝ≥0∞, 2 ≤ q → 1 ≤ s → 1 < 3 / q + 2 / s →   -- the mixed norms
          eLpNorm (fun t => eLpNorm (u n t) q volume) s (volume.restrict (Ioo 0 1)) < ⊤) ∧
      Pairwise fun m n =>                                  -- pairwise distinct
        ¬ uncurry (u m) =ᵐ[volume.restrict (Ioo 0 1 ×ˢ univ)] uncurry (u n)
\end{lstlisting}

The time interval in Definition~1
is $[0,T)$, so we take $T=1$ and require smoothness on $(0,1]\times\R^3$, one-sided
at $t=1$. The energy inequality extends to $t=1$ by Fatou's lemma and monotone convergence (\href{https://github.com/lean-dojo/BlowupZoo/blob/\FBCommit/NavierStokes/Nonuniqueness/LerayHopfFamily.lean\#L417-L427}{\leanname{LerayHopfFamily.energyInequality_one}}).
The predicate \leanthm{ns.IsSolution}{LerayHopf.IsSolution} adds the requirement
$u(0,\cdot)=u_{\mathrm{in}}$ almost everywhere to the initial condition in the weak
formulation; for $T>0$ and $u_{\mathrm{in}}\in L^2_\sigma$, it implies \leanname{IsLerayHopf}.
The constructed solutions also converge strongly to the datum in $L^2$ (Section~\ref{sec:ns-unstable}).
The exponents in the listing belong to $[0,\infty]$: in particular, the condition on $L^s_tL^q_x$ also covers $q=\infty$, $1\le s<2$, and $s=\infty$, $2\le q<3$.
The additional exponents $0<q<1$ for the initial datum follow from compact support and
integrability; $q=0$ requires strong measurability almost everywhere.

We use lower Lebesgue integrals in the global energy inequality, since the Bochner
integral in Lean is defined even for nonintegrable functions. The nonnegative energy
terms can then take the value $+\infty$, and the inequality implies their finiteness.
The integrands in the weak formulations are integrable by the energy bounds,
$p\in L^{3/2}_{\mathrm{loc}}$ and the smoothness and compact support of the test fields.

\subsection{Correspondence between the formal results}

The record \leanthm{ns.Theorem1}{NavierStokes.Nonuniqueness.LerayHopfFamily}
contains clauses~(i)--(iii) of Theorem~\ref{thm:hwy}
(\leanthm{ns.thm1}{NavierStokes.Nonuniqueness.exists_lerayHopfFamily}).
Both constructions establish Listing~\ref{lst:hwy}. The original construction proves
clause~(iv) directly for all $T>0$; the velocities are defined on all real times, but
only their behavior near zero is used. No continuation as a solution past $t=1$ is asserted.
For the determinant construction, the same exclusion for $T=1$ follows from
\leanthm{ns.serrin}{prodiSerrinUniqueness} via
\leanthm{ns.ps}{LerayHopfFamily.not_isProdiSerrin}. In the uniqueness proof, on each
$(0,T')$, $0<T'<T$, the condition $3/q+2/s\le1$ gives the critical time exponent
$2q/(q-3)$ by the embedding on a finite time interval.

\paragraph{Independent comparison.}
Table~\ref{tab:statements} summarizes the three successful Comparator\,\cite{comparator2025}
checks at the pinned build. The configurations for the
\href{https://github.com/lean-dojo/BlowupZoo/blob/\FBCommit/ComparatorChallenges/NavierStokesNonuniquenessNovember.statement.json}{original}
and \href{https://github.com/lean-dojo/BlowupZoo/blob/\FBCommit/ComparatorChallenges/NavierStokesNonuniqueness.statement.json}{determinant}
constructions check Listing~\ref{lst:hwy} (\lnk{ns.nov.chal}{independent statement}).
The \href{https://github.com/lean-dojo/BlowupZoo/blob/\FBCommit/ComparatorChallenges/NavierStokesNonuniquenessExact.statement.json}{third configuration}
checks Theorems~1 and~2 of \cite{hou2025nonuniqueness}
(\lnk{ns.exact.chal}{independent statement}) through \leanname{NavierStokes.nonuniqueness_exact},
which follows from \leanname{exists_lerayHopfFamily_bogovskii} and \leanname{exists_profileEigenpair}.
All three checks match the definitions and use only the three standard axioms.
Comparator checks statements, definitions and axioms: the pinned configurations turn off its
replay of the proofs, which Lean's kernel checks when the library is built. We built the library
on two machines from the same commit, first in our working tree and then from a fresh clone, in
which every module except Mathlib's precompiled files was compiled from source. Both builds
succeeded, and on the second machine the axiom checks of the main theorems again printed only
\texttt{propext}, \texttt{Classical.choice} and \texttt{Quot.sound}. The
\href{https://github.com/lean-dojo/BlowupZoo/blob/afd4b2066926f93f5cc5995cf17cc40fe16f6481/NavierStokes/Nonuniqueness/VERIFICATION.md}{verification summary}
records the exact revisions, the build commands and results, the axiom outputs and each Comparator result,
together with a separate kernel replay of the alternative construction. We also compared the definitions and statements with the original paper. The programs that generated the certificates, the verification scripts and the build and Comparator logs of both machines are archived on Zenodo\,\cite{blowupzoo2026archive}.

\begin{table}[htbp]
\centering\small
\caption{The main formal statements and their comparison with independent statements.
The first three declarations belong to \leanname{NavierStokes.Nonuniqueness.Exact.November}.}\label{tab:statements}
\begin{tabular}{@{}>{\raggedright\arraybackslash}p{0.36\linewidth}>{\raggedright\arraybackslash}p{0.36\linewidth}>{\raggedright\arraybackslash}p{0.22\linewidth}@{}}
\toprule
Statement & Declaration & Comparison \\
\midrule
Theorem~\ref{thm:hwy}, original construction
& \leanthm{ns.nov.thm1}{exists_lerayHopfFamily_bogovskii}
& Comparator (Theorems~1 and~2) \\

Theorem~\ref{thm:hwy2}, exact profile and unstable eigenpair
& \leanthm{ns.nov.thm2s}{exists_profileEigenpair_sharp}
& Comparator for the underlying theorem; manual comparison of the sharper Lean bounds \\

Listing~\ref{lst:hwy}, original construction
& \leanthm{ns.nov.statement}{nonuniqueness}
& Comparator (original construction) \\

Listing~\ref{lst:hwy}, alternative construction
& \leanthm{ns.main}{NavierStokes.nonuniqueness}
& Comparator (alternative construction) \\
\bottomrule
\end{tabular}
\end{table}
\FloatBarrier
\section{Self-similar instability and nonuniqueness}\label{sec:architecture}

The scaling of \eqref{eq:ns} suggests the self-similar ansatz $u(t,x)=t^{-1/2}\tilde U(x/\sqrt t)$. With
$\xi=x/\sqrt t$, the profile $\tilde U$ must solve
\begin{equation}\label{eq:profile}
  -\tfrac12\tilde U-\tfrac12\xi\cdot\nabla\tilde U+\Pi(\tilde U\cdot\nabla\tilde U)
  -\Delta\tilde U=0,\qquad \operatorname{div}\tilde U=0.
\end{equation}
Here $\Pi$ is the Leray projection. The profile has the asymptotic behavior
$\tilde U(\xi)\sim|\xi|^{-1}A(\xi/|\xi|)$, as in (1.7). Such a far
field is generally not in $L^2(\R^3)$, so it must be localized to obtain finite-energy initial
data. To study instability, write a perturbation of the self-similar solution as
\[
 u(t,x)=t^{-1/2}\bigl(\tilde U(\xi)+\phi(\tau,\xi)\bigr),\qquad \tau=\log t.
\]
As $t\downarrow0$, we have $\tau\to-\infty$. The perturbation equation is
$\partial_\tau\phi-\mathcal L_{\tilde U}\phi+\Pi(\phi\cdot\nabla\phi)=0$, where
\begin{equation}\label{eq:linearization}
  \mathcal L_{\tilde U}v=\tfrac12v+\tfrac12\xi\cdot\nabla v
   -\Pi(\tilde U\cdot\nabla v+v\cdot\nabla\tilde U)+\Delta v.
\end{equation}
An eigenvector $v$ with $\mathcal L_{\tilde U}v=\mu v$ and $\mu>0$ gives the linearized
solution $\phi(\tau)=\eu^{\mu\tau}v$. The mode decays as $\tau\to-\infty$, so distinct amplitudes can give perturbations with
the same initial trace. The remaining work is to construct nonlinear solutions in the finite-energy class.

\begin{figure}[tbp]
  \centering
  \begin{tikzpicture}[>=Latex,font=\small,x=1.15cm,y=.85cm]
\draw[->,thin] (-5.25,0)--(.65,0) node[right] {$\tau$};
\draw[->,thin] (0,-1.15)--(0,1.35) node[above] {amplitude};
\draw[densely dotted,black!50] (-5,-1.05)--(-5,1.05);
\node[below left,inner sep=2pt] at (0,0) {$0$};
\node[below] at (-4.9,-1.02) {$\tau\to-\infty$};
\draw[thick,domain=-5:0,samples=80,smooth] plot (\x,{exp(\x)});
\draw[thick,domain=-5:0,samples=80,smooth] plot (\x,{-.7*exp(\x)});
\draw[thick,dashed,domain=-5:0,samples=80,smooth] plot (\x,{.42*exp(\x)});
\fill (0,1) circle (1.5pt) node[right] {$a_1$};
\fill (0,.42) circle (1.5pt) node[right] {$a_2$};
\fill (0,-.7) circle (1.5pt) node[right] {$a_3$};
\node[align=center,anchor=south] at (-2.35,.6) {$a\mathrm{e}^{\mu\tau}$};
\end{tikzpicture}
  \caption{The scalar amplitudes $a\eu^{\mu\tau}$ of a single linear unstable mode,
  with $\mu>0$. They vanish as $\tau\to-\infty$ but differ at $\tau=0$.
  The curves represent linearized amplitudes.}
  \label{fig:instability}
\end{figure}
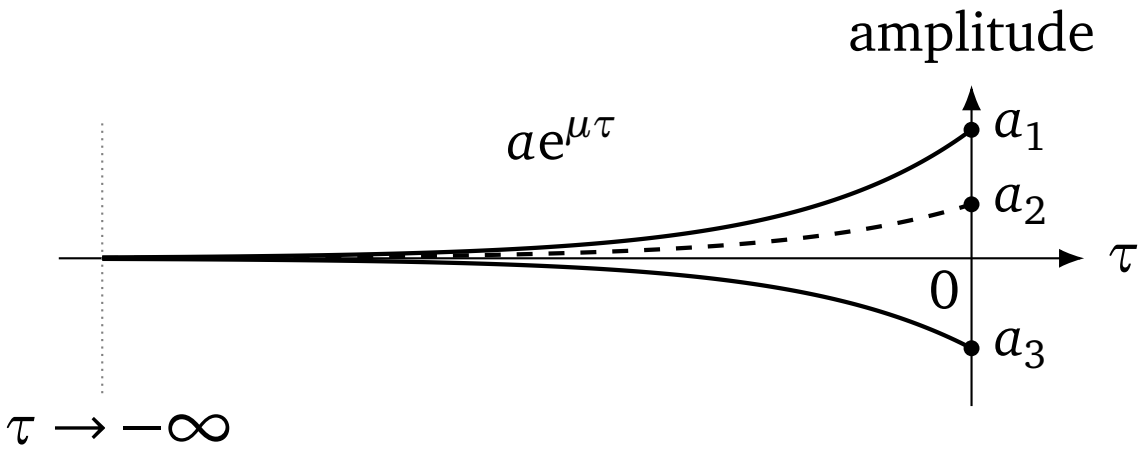

\subsection{From an unstable profile to nonuniqueness}\label{sec:ns-unstable}

We follow the localization and nonlinear argument in
\cite[Section~2.2]{hou2025nonuniqueness}, independently of the numerical construction.
The predicate \leanthm{lp.UnstableProfile}{UnstableProfile} specifies a smooth solution
$(U,P)$ of \eqref{eq:profile}, with pressure, satisfying three conditions. First, $U$ and
its derivatives are bounded, tend to zero at infinity, and belong to $L^4$. Derivatives of
positive order also belong to $L^2$, while $P$ and $\nabla P$ lie in $L^2$. Second,
$U$ differs, outside a neighborhood of the origin, by an $L^2$ field from a divergence-free
far field $|\xi|^{-1}A(\xi/|\xi|)$ with smooth axisymmetric $A$. Third, its
linearization has a real weak eigenvalue $\mu>0$ with a nonzero divergence-free
$H^1$ eigenfunction. No prescribed decay rate or additional spectral hypothesis is required.

\begin{theorem}[Nonuniqueness from an unstable profile]\label{thm:unstable}
If there is an unstable profile, then the conclusion of Theorem~\ref{thm:hwy} holds
(\leanthm{ex.bogovskii}{Exact.exists_lerayHopfFamily_bogovskii}).
\end{theorem}

\noindent Using the explicit localization \eqref{eq:localized} and one unstable eigenvector,
we also obtain Listing~\ref{lst:hwy} (\leanthm{ns.ofUnstable}{Statement.of_unstableProfile}).
For the localization step, we construct a compactly supported divergence-free datum from
the far field. We write the solution as
$u=\tilde u+u_{\mathrm{cut}}+u_{\mathrm{cor}}$, consisting of the self-similar flow, a
term that removes its far-field tail, and a correction with zero initial trace. Set
$u_A=|x|^{-1}A(x/|x|)$ and $\chi_R(x)=\chi(x/R)$ for a smooth radial cutoff $\chi$, equal to one for
$|x|\le1$ and to zero for $|x|\ge2$, so that $\nabla\chi_R=k_R\,x$. Following the original localization argument, we use a Bogovskii operator $B$, a right
inverse of the divergence on functions of mean zero, and take $u_{\mathrm{loc}}=\chi_Su_A-B(\nabla\chi_S\cdot u_A)$ with $S=13R/12$ and $B$ on the shell
$R<|x|<7R/3$ (\leanthm{ex.bogdatum}{isLocalization_bogovskii}). Since $u_A$ is divergence-free,
$\nabla\chi_S\cdot u_A$ has mean zero, and $u_{\mathrm{loc}}$ is divergence-free. The remainder $w=u_A-u_{\mathrm{loc}}$ vanishes for
$|x|<R$, satisfies $\|w\|_{L^4}\le C_AR^{-1/4}$ and is removed by the heat flow:
$u_{\mathrm{cut}}=-\eu^{t\Delta}w$. For the independent statement, we use the explicit localization from PDEAtlas instead:
\begin{equation}\label{eq:localized}
  u_{\mathrm{loc}}=\chi_R\,u_A+k_R\,\bigl(|x|^2u_A-\langle u_A,x\rangle\,x\bigr)
\end{equation}
(\leanthm{lp.localized}{localizedDatum}). Euler's identity for the function homogeneous of degree zero
$\langle u_A,x\rangle$ shows that the divergence of the second term cancels the cutoff error in
the first. More generally, in dimension $d\ge3$, a divergence-free field $v$ smooth away from
the origin and homogeneous of degree $-1$ admits the cutoff
\[
  \chi_R v+\frac{k_R}{d-2}\bigl(|x|^2v-\langle v,x\rangle x\bigr).
\]
Indeed $x\cdot\nabla\langle v,x\rangle=0$ by homogeneity, so the divergence of the vector
in parentheses is $(2-d)\langle v,x\rangle$. Its radial component is zero and $k_R$ is radial, so the term containing $\nabla k_R$ vanishes. The correction is supported in the cutoff shell; if $v$ is divergence-free in distributions, so is the localized field. PDEAtlas formalizes the case $d=3$; the identity for $d\ge3$ is the
calculation above, not a separate formal theorem.

Perturbations of $U$ evolve, in the variables $(\xi,\tau)$, by a semigroup $\mathcal S(\tau)$, a
perturbation of the heat flow $\mathcal S_0(\tau)$ in similarity variables. Let $\mathcal T=\mathcal S(1)$ and $\mathcal T_0=\mathcal S_0(1)$ be the semigroup operators at time one on $L^2$. We prove that $\|\mathcal T_0\|\le\eu^{-1/4}$, that
$\mathcal T-\mathcal T_0$ is compact because $U$ and $\nabla U$ vanish at infinity
(\leanthm{lp.compact}{isCompactOperator_profileSemigroup_sub}), and that
$\eu^\mu>1$ is an eigenvalue of $\mathcal T$. It follows that the spectrum outside the
disc of radius $\eu^{-1/4}$ consists of isolated eigenvalues, with finitely many outside any
larger disc. The Riesz projection $\mathcal P$ onto the spectral subspaces of all generator eigenvalues
with positive real part has finite rank. The spectral argument uses the complex realization
of the operator; we prove that $\mathcal P$ preserves real fields. The powers $\mathcal T^n(1-\mathcal P)$ on the complementary spectral subspace grow more slowly than $\eu^{\omega n}$ for every $\omega>0$,
while inverse powers on the unstable part decay faster than $\eu^{-\omega n}$ for every $\omega$
below the least of these real parts (\leanthm{ex.riesz}{exists_rieszDichotomy}).

We construct the nonlinear correction as an ancient solution for $\tau\le0$, prescribing its unstable coordinate at $\tau=0$:
$\mathcal PU_{\mathrm{cor}}(0)=y$ for a small real field $y$ in the range of $\mathcal P$. The corresponding homogeneous term is $\mathcal S(\tau)y$ in the Duhamel formula, where $\mathcal S$ is inverted on the range of $\mathcal P$. The integral
equation is solved by contraction in a weighted space of continuous $H^3$-valued paths, for every
cutoff radius $R\ge R_0$ and every such $y$ with $\|y\|_{L^2}\le\varepsilon(R)$
(\leanthm{ex.fixedpoint}{IsLocalization.exists_fixedPoint_of_field}). The correction is constructed in the full space of the nonlinear problem, not restricted
to the odd eigenspace. Bootstrapping gives smoothness for positive times and the strong trace
$\|u(t)-u_{\mathrm{loc}}\|_{L^2}\to0$ as $t\downarrow0$. The energy bounds
$u\in L^\infty L^2$, $\nabla u\in L^2L^2$ and $p\in L^1L^2$ give suitability
and energy equality (\leanthm{lp.suitable}{suitableLerayHopf_of_classical}). Distinct
unstable coordinates give distinct slices at time one; weak $L^2$ continuity then gives
pairwise distinct solutions on the slab (\leanthm{ns.distinct}{velocityL2Slice_one_eq_of_ae_eq}).
For clause~(iv), the rescaled correction tends to zero, and for $q>3$ and all sufficiently
small $t>0$ the original construction yields
\[
 \|u_n(t)\|_{L^q}\ge\tfrac12\|\tilde U\|_{L^q}\,t^{-(1-3/q)/2}.
\]
Since $s(1-3/q)/2\ge1$ in the Prodi--Serrin range, the time integral of the $s$th power
diverges at zero (\leanthm{ex.notps}{IsLocalization.not_isProdiSerrin_velocity}).

\section{The Hou--Wang--Yang construction}\label{sec:formalization}

\subsection{The approximate profile and its residual}\label{sec:ns-profile}

Following \cite[Sections~4.1--4.4 and~2.1]{hou2025nonuniqueness}, we represent the approximate
profile $\bar U$ by a finite trigonometric expansion. The profile is axisymmetric and even in $z$:
its horizontal components are even and its vertical component is odd. The parities are reversed
in the odd sector used for the eigenfunction. We set $r=|x|$ and
$\beta=\arctan(r/22)$ and use the polar angle $\theta$. The spherical components are
$\cos\beta$ times trigonometric polynomials, with $700$ radial and $350$ angular modes
($701$ radial modes for the polar component). The coefficients specify exact dyadic rationals (Section~\ref{sec:numerics}). A three-term identity defines the polar component from the radial one and ensures that the field is
divergence-free away from the origin (\leanthm{ns.cand.div}{divergence_cartesianVelocity}) and,
since the field is continuous at the origin, in distributions
(\leanthm{ns.cand.wdiv}{distributionallyDivergenceFree_cartesianVelocity}). Moreover, for a homogeneous
function $A$ of degree zero, the difference $\bar U-|x|^{-1}A$ has derivatives of order
$k$ bounded by $O(|x|^{-3-k})$ for every $k$
(\leanthm{ns.cand.far}{hasSymbolDecay_cartesianVelocity_sub_farField}). 

For a pressure $\bar P$ in the same trigonometric class, define the residual
$E=-\frac12\bar U-\frac12\xi\cdot\nabla\bar U+(\bar U\cdot\nabla)\bar U-\Delta\bar U+\nabla\bar P$.
We obtain the bound (4.65),
\begin{equation}\label{eq:epsU}
  \|E\|_{L^2(\R^3)}\le\varepsilon_U=4.97\cdot10^{-6}
\end{equation}
(\leanthm{ex.eq465}{Residual.profile_residual_le}). To bound the exact $L^2$ norm, we change variables
$(r,\theta)\mapsto(\beta,\theta)$. The frame components of
$(\sin\beta/\cos^2\beta)\,E$ are trigonometric polynomials. An exact integration rule
for their squared sum against $\sin\theta$ uses trapezoidal nodes in $\beta$ and weighted
nodes in $\theta$ (\leanthm{lp.exactquad}{integral_integral_sum_sq_mul_sin_eq_rule}). It
expresses $\|E\|_{L^2(\R^3)}^2$ as $22^3\cdot4\pi$ times a finite sum over
$1{,}411\times1{,}411$ nodes. The row bounds and the errors introduced by evaluating the node formulas are
certified separately in Section~\ref{sec:residual-cert}.

\subsection{Coercivity modulo finite rank}\label{sec:ns-compensation}

We seek an exact profile of the form $\tilde U=\bar U+U$, with $U$ divergence-free. Its
equation is $LU+(U\cdot\nabla)U+\nabla p=-E$, where the linearization $L$ is written
with positive diffusion. For divergence-free $U\in H^1_0$ on a ball, integration by parts yields
\begin{equation}\label{eq:form}
  \langle LU,U\rangle=\tfrac14\|U\|_{L^2}^2+\|\nabla U\|_{L^2}^2+\int\langle S(x)\,U,U\rangle\,\dd x,\qquad
  S=\tfrac12\bigl(\nabla\bar U+\nabla\bar U^{\mathsf T}\bigr).
\end{equation}
Coercivity is not immediate from this identity because $S$ need not be bounded below by
$-\frac14I$. Since $\nabla\bar U$ decays, the obstruction is localized. The original
construction introduces a symmetric compensation matrix $Q$ supported in $B=B(0,32)$,
with $S+Q\succeq-\eta_1I$ and $\eta_1=0.1909$. This leaves a coercivity margin
$\frac14-\eta_1=0.0591$. We then control the compact perturbation $-Q$ using finitely many modes.

\begin{proposition}[Pointwise compensation bounds]\label{prop:compensation}
For every $x\ne0$ and every $v\in\R^3$,
\[
  \bigl\langle(\nabla\bar U(x)+Q(x))\,v,v\bigr\rangle\ge-\tfrac{1909}{10000}|v|^2,\qquad
  0\le\langle Q(x)\,v,v\rangle\le\tfrac{447}{100}|v|^2,
\]
which are (4.71), (4.70) and (4.72) of \cite{hou2025nonuniqueness} (\leanthm{ex.eq471}{November.strain_compensation},
\leanthm{ex.eq470}{November.compensation_nonneg} and \leanthm{ex.eq472}{November.compensation_le}).
\end{proposition}

The compactified grid estimates establishing these inequalities are discussed in
Section~\ref{sec:matrix-cert}. The perturbation by $Q$ is not small in norm: its largest
eigenvalue is approximately $4.469$ in a floating-point evaluation. We capture its large part
in a finite-dimensional subspace relative to the energy form
$\mathcal E(u,v)=\langle\nabla u,\nabla v\rangle+\eta_2\langle u,v\rangle$ on $B$, where
$\eta_2=\frac1{200}$.

\begin{proposition}[Capture]\label{prop:capture}
In each of the two symmetry sectors, let $V_N$ be the span of the Stokes modes of $B$ whose
roots are less than $100$, and let $\bar\psi_1,\dots,\bar\psi_m\in V_N$ be the stored approximate
eigenvectors, with $m=18$ for even axisymmetric fields, the sector of the profile, and $m=25$ for
odd ones, the sector of the eigenfunction. Every $u\in V_N$ of the sector with
$\int_B\langle Qu,\bar\psi_j\rangle=0$ for all $j$ satisfies
\[
  \int_B\langle Qu,u\rangle\le K_6\,\mathcal E(u,u),
\]
with $K_6=0.449$ for even and $K_6=0.445$ for odd fields. The defects $\varepsilon_3$ and
$\varepsilon_4$ of \cite[Lemmas~1 and~2]{hou2025nonuniqueness} are at most $2.8\cdot10^{-7}$ in both sectors, with
$\|I-G_E\|_F<1$ (\leanthm{ex.eq474}{November.even_capture_le}, \leanthm{ex.eq475}{November.odd_capture_le},
\leanthm{ex.eq476}{November.gram_errors_le}).
\end{proposition}

The fields $\bar\psi_j$, with the stored values
$\bar\lambda_j>0$, are approximate eigenpairs of the generalized eigenproblem
$\int_B\langle Qu,v\rangle=\lambda\mathcal E(u,v)$, displayed in \cite[p.~31]{hou2025nonuniqueness}.
The Stokes modes are eigenfunctions on the divergence-free $H^1(B)^3$ space with the
natural boundary condition for $\mathcal E$. Their eigenvalues are $(\alpha/32)^2$,
where $\alpha$ is a root of the corresponding boundary equation. The odd sector also
contains the constant mode $e_z$, with root zero. The finite-dimensional estimate requires a bound on the omitted modes. We prove that weak
eigenfunctions in either symmetry sector lie in the closed span of the corresponding Stokes modes
(\leanthm{lp.complete}{eigen_mem_closure_modes}). On the $\mathcal E$-orthogonal complement
of $V_N$ we obtain
$\|u\|_{L^2(B)}^2\le(\eta_2+(100/32)^2)^{-1}\mathcal E(u,u)$
(\leanthm{lp.tail}{tail_bound}), and $(\eta_2+(100/32)^2)^{-1}\le0.1024$ gives (4.73). To justify the cutoff, interval certificates enclose the retained roots and exclude all other roots below $100$
(\leanthm{ns.roots}{roots_of_rootEnclosureList}). The remaining matrix estimates, including certified eigenvalue counts in dimensions
$1257$ and $1260$, are given in Section~\ref{sec:matrix-cert}.

\subsection{Correction to an exact self-similar profile}\label{sec:ns-exact}

For the profile equation, the capture estimate in the even sector leaves a rank-$18$ obstruction.
We remove it using a finite family of approximate solutions of linear equations (the
finite-rank fields). For
each captured mode the data contain, up to sign\,\cite[p.~64]{hou2025nonuniqueness}, a
divergence-free field $\varphi_j$ approximating
$L\varphi_j+\nabla\pi_j=Q\bar\psi_j$, and we set
$Gh=\sum_j\bar\lambda_j^{-1}\langle Q\bar\psi_j,h\rangle\varphi_j$.
We write the correction as $U=U_1+U_2$ with $U_2=GU_1$, as in (4.24)--(4.26). The correction $U_2$ absorbs the finite-dimensional terms, leaving a coercive equation for
$U_1$. The certificates bound the residuals of the $18$ approximate equations, the
gradients and cross terms of the stored fields, and three norms of $G$. On each ball
$B(0,\rho)$, $\rho\ge32$, the linear part on the even axisymmetric, divergence-free
subspace of $H^1_0(B(0,\rho))^3$ is bounded below by
$a^U\|u\|_{L^2}^2+b^U\|\nabla u\|_{L^2}^2$, with $a^U=0.0541$ and $b^U=0.0932$. By (4.88) to (4.90),
$a^U\le\frac14-\eta_1-M_2$ and $b^U\le1-M_1$, where $M_1<0.9068$ and $M_2<0.005$ are the constants in Lemma~3. Here $M_2$ accounts for the residuals of the $18$ equations.

A fixed point of the map (4.27) exists in the ball
$\eta_U\|u\|_{L^2}^2+\|\nabla u\|_{L^2}^2\le R_U^2$ of (4.35), $\eta_U=a^U/b^U$, as soon as
$M_4=(a^U)^2-4M_3\,\varepsilon_U>0$, where $M_3<4.42$ bounds the nonlinear term. This is Assumption~6 (\leanthm{ex.assumption6}{profileBoundedMapping}). Lax--Milgram gives the solution
operator, the inequalities make the map preserve the ball, and Schauder's theorem supplies a fixed
point (\leanthm{ex.prop1}{exists_profilePerturbation}; the formal theorem assumes local Lipschitz continuity of $\bar U$ rather than $H^2_{\mathrm{loc}}$, and the candidate satisfies this assumption). Weak limits as $\rho\to\infty$ give the correction on $\R^3$.
The required forms of Schauder's and Brouwer's theorems were not available in Mathlib, so
in PDEAtlas we derive Schauder's theorem from Brouwer's, and prove Brouwer's theorem
using the nonexistence of a smooth retraction of the closed ball onto its boundary
(\leanthm{lp.schauder}{exists_isFixedPt_of_compact_embedding_on}).

We obtain the eigenpair by a similar argument, following \cite[Section~4.4]{hou2025nonuniqueness}, with
the $25$ odd finite-rank fields and a correction orthogonal to $\bar v$. As in Assumption~1,
$\bar v$ is the stored eigenfunction divided by its $L^2$ norm, and $\bar\lambda$ is the stored eigenvalue
shifted so that the residual of the eigenpair equation at $\bar\lambda$ is also orthogonal to $\bar v$.
By (4.66) this residual has $L^2$ norm at most $\varepsilon_v=4.81\cdot10^{-6}$. The map (4.48) keeps the part of the eigenvalue correction that is linear in $v$ at its input;
its forcing contains the correction $U$ of the profile. Assumption~7, verified with
$\eta_v=0.232$ and $R_v=0.00016$ (\leanthm{ex.assumption7}{eigenpairBoundedMapping}), makes the
map preserve the energy ball of radius $R_v$. We obtain $\|v\|_{L^2}+|\lambda|\le1700\,(\varepsilon_v+\varepsilon_U)<0.0167$ and,
using (4.99)--(4.103), the sharper bound $|\lambda|<0.00243$ on the energy ball.
Together with $\bar\lambda\le-0.1131$ from (4.67), this gives
$\bar\lambda+\lambda<-0.1106$.

\begin{theorem}[Hou, Wang and Yang {\cite[Theorem~2 and Propositions~1 and~2]{hou2025nonuniqueness}}, formal version]\label{thm:hwy2}
Let $(\bar U,\bar P,\bar v,\bar q,\bar\lambda)$ be the approximate profile and eigenpair from the
original computations of Hou, Wang and Yang, $\varepsilon_U=4.97\cdot10^{-6}$ and $\varepsilon_v=4.81\cdot10^{-6}$.
There are divergence-free $U,v\in H^1(\R^3;\R^3)$ and $\lambda\in\R$ with
$\|U\|_{L^2}<0.000487$, $\|\nabla U\|_{L^2}<0.000445$, $\langle v,\bar v\rangle=0$, $|\lambda|<0.00243$ and
$\|v\|_{L^2}+|\lambda|\le1700\,(\varepsilon_v+\varepsilon_U)$ such that, for the smooth
representative $\tilde U$ of $\bar U+U$, the triple $(\tilde U,\bar v+v,\bar\lambda+\lambda)$ is a
weak solution of \cite[(1.12)]{hou2025nonuniqueness} with $\tilde U\in H^1_{\mathrm{loc}}$, $\bar v+v\in H^1$
nonzero and $\bar\lambda+\lambda<-0.1106$, and $\tilde U(\xi)=|\xi|^{-1}A(\xi/|\xi|)+O(|\xi|^{-2})$ as
$|\xi|\to\infty$, where $A$ is the angular datum of $\bar U$, which satisfies \cite[(1.8)]{hou2025nonuniqueness}
(\leanthm{ns.nov.thm2s}{exists_profileEigenpair_sharp}).
\end{theorem}

\noindent The sharper bounds on $U$, $\nabla U$ and $\lambda$ come from (4.95), (4.96)
and (4.103), and the bound $\bar\lambda+\lambda<-0.1106$ from Step~6. The general
result \leanthm{ns.nov.thm2}{exists_profileEigenpair} instead gives
$\|U\|_{L^2}\le2(1+4.29)\,\varepsilon_U/a^U$, with $a^U=0.0541$, and the bound
$1700\,(\varepsilon_v+\varepsilon_U)$ on $\|v\|_{L^2}+|\lambda|$.
Neither statement asserts uniqueness of the exact profile. The eigenpair equation, like the profile
equation, holds against all smooth, compactly supported, divergence-free test fields. The record \leanname{ProfileEigenpair} formalizes Theorem~2, with the additional
nonzero eigenfunction condition from Proposition~2. We prove smoothness and the far-field
estimates of Propositions~3 and~4 using difference quotients, an induction on
mollified equations, the weighted bounds (2.19) and (2.22), and Agmon's inequality on dyadic
annuli. The proofs apply to every candidate with the profile clauses of Assumption~1 that
satisfies the profile equation weakly with a residual $E$, and to every correction with the
conclusion of Proposition~1 for this $E$ (\leanthm{ex.prop3}{contDiff_smoothProfile},
\leanthm{ex.prop4}{isLittleO_isBigO_smoothProfile_sub}).
In the original proof, the rate in Proposition~4 is used to put
$\tilde U-\eu^{\Delta}u_{\mathrm{in}}$ in $L^q$ for $q>2$\,\cite[p.~19]{hou2025nonuniqueness}.
Our argument in Section~\ref{sec:ns-unstable} only needs the $L^2$ remainder, together
with the other hypotheses of Theorem~\ref{thm:unstable}.

\section{A determinant criterion for spectral instability}\label{sec:ns-det}

For the nonuniqueness argument of Section~\ref{sec:architecture}, it suffices to find one
real unstable eigenvalue. In this section we obtain it without the fixed-point argument for the eigenpair in
Section~\ref{sec:ns-exact}. The reduction is of Birman--Schwinger type; finite-dimensional
determinants and their relation to spectral problems have a long history (see, for example,
\cite{gesztesy2007evans}). We use coercivity and approximate solutions of finitely many linear equations to determine the sign of the reduced determinant. 

\subsection{The abstract criterion}

\begin{proposition}[Finite-rank determinant criterion]\label{prop:det}
Let $X$ be a real Hilbert space continuously embedded in $L^2$, and let $L^\star\colon D\to X^*$ be
linear on a subspace $D\subseteq X$. Let $\ell\colon X\to\R^m$ be bounded and linear, with transpose
$\ell^\dagger$, and let $\Phi\colon\R^m\to D$ be linear.
Assume $L^\star+\ell^\dagger\ell$ maps $D$ onto $X^*$, and that for some $a,c_F>0$,
\[
\begin{aligned}
\langle L^\star h,h\rangle+|\ell h|^2 &\ge a\|h\|_X^2 &&(h\in D),\\
\langle L^\star(h+\Phi\ell h),h\rangle &\ge a\|h\|_X^2 &&(h\in D),\\
|\ell h|^2 &\le c_F\|h\|_{L^2}^2 &&(h\in X).
\end{aligned}
\]
If $\det(I_m+\ell\Phi)<0$, then $L^\star h=\lambda h$ for some $\lambda\in(-c_F,0)$ and nonzero
$h\in D$. The equation is understood in the weak sense, with the $L^2$ pairing on the right
(\leanthm{lp.det}{exists_eigenvalue_of_det_neg}).
\end{proposition}

\noindent Write $J$ for the $L^2$ pairing and
$A_\mu=L^\star+\ell^\dagger\ell+\mu J$. For $\mu\ge0$, the first inequality gives
coercivity with constant $a$, and surjectivity follows from that of $A_0$ by the method
of continuity. Its inverse $R_\mu:X^*\to D\subset X$ satisfies $\|R_\mu\|\le1/a$.
The resolvent identity gives $\|R_\mu-R_\nu\|\le a^{-2}\|J\||\mu-\nu|$, so
$d(\mu)=\det(I_m-\ell R_\mu\ell^\dagger)$ is continuous. A nonzero kernel vector
$z$ of $I_m-\ell R_\mu\ell^\dagger$ gives $h=R_\mu\ell^\dagger z\ne0$ with
$\ell h=z$ and $(L^\star+\mu J)h=0$; conversely, such an $h$ gives a nonzero
$z=\ell h$.

To determine the sign at zero, put $E=L^\star\Phi-\ell^\dagger$. Both endpoints of
$A_0+sE\ell$, $0\le s\le1$, are coercive by hypothesis, hence so is the segment.
The matrix $I_m+s\ell R_0 E$ is invertible along it: a nonzero kernel vector $z$
would give $h=-sR_0Ez\in D$ with $\ell h=z$ and $(A_0+sE\ell)h=0$.
Its determinant is therefore positive. At $s=1$,
\[
 I_m+\ell R_0E=(I_m-\ell R_0\ell^\dagger)(I_m+\ell\Phi),
\]
using $A_0\Phi=L^\star\Phi+\ell^\dagger\ell\Phi$. Thus
$d(0)\det(I_m+\ell\Phi)>0$, and $d(0)<0$. For $\mu\ge c_F$, the third
inequality makes $A_\mu-s\ell^\dagger\ell$ coercive for $0\le s\le1$.
The same argument using a vector in the kernel shows $\det(I_m-s\ell R_\mu\ell^\dagger)>0$,
in particular $d(c_F)>0$. Continuity now gives a zero in $(0,c_F)$, proving
Proposition~\ref{prop:det}. The Lean version allows a real normed space and a bounded
form $J$ with $|\ell h|^2\le c_F\langle Jh,h\rangle$. In our application,
$L^\star=-\mathcal L_{\tilde U}$, so a negative eigenvalue $\lambda$ corresponds to
an unstable mode with $\mu=-\lambda>0$.

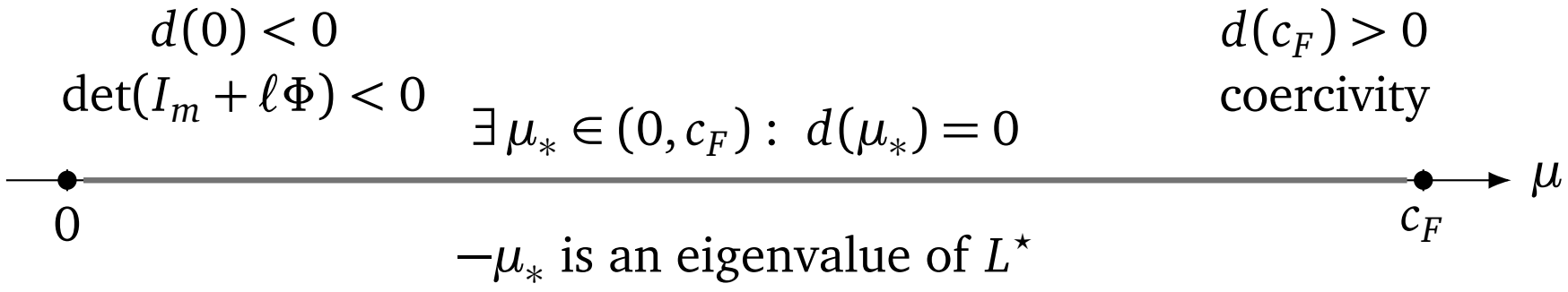
\begin{figure}[tbp]
  \centering
  \begin{tikzpicture}[>=Latex,font=\small,x=1cm,y=1cm,
  note/.style={align=center,inner sep=2pt}]
\draw[->,thin] (-.45,0)--(10.65,0) node[right] {$\mu$};
\draw[thin] (0,-.08)--(0,.08) node[below=.13cm] {$0$};
\draw[thin] (10,-.08)--(10,.08) node[below=.13cm] {$c_F$};
\draw[very thick,black!55] (.12,0)--(9.88,0);
\fill (0,0) circle (2pt); \fill (10,0) circle (2pt);
\node[note,anchor=south west] at (-.12,.35) {$d(0)<0$\\$\det(I_m+\ell\Phi)<0$};
\node[note,anchor=south east] at (10.12,.35) {$d(c_F)>0$\\coercivity};
\node[note,anchor=south] at (5,.1) {$\exists\,\mu_*\in(0,c_F):\ d(\mu_*)=0$};
\node[note,anchor=north] at (5,-.32) {$-\mu_*$ is an eigenvalue of $L^\star$};
\end{tikzpicture}
  \caption{The two sign tests in Proposition~\ref{prop:det}. The sign at zero is transferred
  from the finite matrix by coercivity. Coercivity also gives the sign at $c_F$. Continuity
  supplies a zero in $(0,c_F)$; no monotonicity or uniqueness of the zero is assumed.}
  \label{fig:determinant}
\end{figure}

\subsection{Application to the self-similar profile}

The second construction starts from a refined candidate with $1200$ radial and $150$ angular modes, obtained from the earlier candidate in \cite{hou2026code}, which has $300$ radial modes, by one floating-point Gauss--Newton step in
a least-squares problem. The compensation matrix is the one released with that candidate, and the
roots of the ball modes come with the certified enclosures of Section~\ref{sec:ns-compensation},
which both proofs use. We computed the refined candidate, $19$ even and $25$ odd eigenvectors of the ball problem, and the corresponding finite-rank fields. 
Throughout this section $\bar U$ denotes the refined candidate, and $Q$, $\bar\psi_j$ and the constants refer to this second data set. Its residual is at most $\varepsilon_U=1.4\cdot10^{-6}$
(\leanthm{ns.residual.eucl}{lintegral_sq_frozenStationaryResidual_le_cert}). The compensation
holds with $\eta_1=0.199$, but only $Q\succeq-\frac1{5000}I$ is certified, so the capture estimate
uses $Q+\frac1{5000}\mathbf 1_B$ (\leanthm{ns.comp}{frozen_fluid_compensation},
\leanthm{ns.Qmin}{publishedCompensation_quadForm_ge}; Section~\ref{sec:numerics}). Writing $\hat\lambda_j$ for the computed eigenvalues multiplied by $1-2^{-12}$, the capture estimate bounds
$\int_B\langle Qf,f\rangle-\sum_j\hat\lambda_j^{-1}(\int_B\langle f,Q\bar\psi_j\rangle)^2$ by
$M_1\|\nabla f\|_{L^2}^2+M_2\|f\|_{L^2}^2$, with $M_1\approx0.90588$ and $M_2\approx0.004532$ for the
$25$ odd modes (\leanthm{ns.capture.odd}{odd_capture_of_certificates}). With the $19$ even
fields the coercivity constants are $a=0.04251$ and $b=0.103$
(\leanthm{ns.coercive}{profileForm_coercive}), and a fixed point of (4.27) exists in the set
$\{\|U_1\|_{L^2}\le r_0,\ \|\nabla U_1\|_{L^2}\le r_1\}$ as soon as
\begin{equation}\label{eq:budget}
  \varepsilon_U+M_3\,r_0^2\le a\,r_0,\qquad a\,r_0^2\le4\,b\,r_1^2
\end{equation}
(\leanthm{ns.budget}{Frozen.budget}, \leanthm{ns.gbudget}{Frozen.gradient_budget}), with
$M_3\approx4.4544$. This gives a smooth exact profile $\tilde U=\bar U+U_1+U_2$
(\leanthm{lp.regularity}{contDiff_of_weak_profile}) with
$\|U_1\|_{L^2}\le r_0=83/2500000$, $\|\nabla U_1\|_{L^2}\le r_1=107/10^7$,
$\|U_2\|_{L^2}\le\frac{447}{100}r_0$, $|U_2|\le\frac{159}{1000}r_0$ and
$|\nabla U_2|\le\frac{311}{1000}r_0$ almost everywhere (\leanthm{ns.theorem2}{hasUnstableCorrection}).

To apply Proposition~\ref{prop:det}, take $m=25$ and let $X$ be the closure in $H^1(\R^3)^3$ of the odd, axisymmetric, divergence-free test
fields, with the norm $\|h\|_X^2=\|\nabla h\|_{L^2}^2+c\,\|h\|_{L^2}^2$, where $c=0.493$ is chosen so that
$(1-M_1)\,c\le\frac14-\eta_1-M_2$, and $D$ consists of the $h\in X$ for which the drift
$\xi\cdot\nabla h$ pairs boundedly with $X$. Let $L^\star$ and $L$ be the weak linearizations at $\tilde U$ and $\bar U$, respectively, with the sign convention of Section~\ref{sec:ns-compensation}. Then
$L^\star=L+C$ with $C$ the linearized convection by $U_1+U_2$. The coordinates are
$\ell_j(h)=\hat\lambda_j^{-1/2}\int_B\langle Q\bar\psi_j,h\rangle$ for the $25$ captured odd modes, so that
the third inequality holds with $c_F=\sum_j\hat\lambda_j^{-1}\|Q\bar\psi_j\|_{L^2(B)}^2$, and
$\Phi y=\sum_jy_j\hat\lambda_j^{-1/2}F_j$ for $25$ stored odd fields $F_j$, approximate solutions of the
linearized equation at $\bar U$ with right side $Q\bar\psi_j$.

The capture estimate makes $L+\ell^\dagger\ell+\mu J$, $\mu\ge0$, coercive on the test fields with the
constant $1-M_1\approx0.09412$, so these operators map $D$ onto $X^*$ by
\leanthm{lp.graph}{existsUnique_weighted_graph_solution}, whose proof applies Lax--Milgram on balls,
where the drift is bounded, and passes to a weak limit in $D$, as in \cite[Remark~6 and Section~4.3]{hou2025nonuniqueness}. The bounds on $U_1$ and $U_2$ give $\|C\|\le\varepsilon=3.72\cdot10^{-5}$. Since the inverse of $L+\ell^\dagger\ell$
has norm at most $(1-M_1)^{-1}$, a Neumann series gives surjectivity of
$L^\star+\ell^\dagger\ell$ on the same domain $D$. Gram matrices give $\|h+\Phi\ell h\|_X\le t_G\|h\|_X$ with $t_G=1200$, while the residuals of the $25$ equations give $\|L\Phi\ell h-\ell^\dagger\ell h\|_{X^*}\le\delta\|h\|_X$ with $\delta=\frac1{100}$. Since
$L^\star(h+\Phi\ell h)=(L+\ell^\dagger\ell)h+(L\Phi\ell h-\ell^\dagger\ell h)+C(h+\Phi\ell h)$, the first
two inequalities of Proposition~\ref{prop:det} hold with $a$ replaced by
\[
  1-M_1-\delta-\varepsilon\,t_G>0.09412-0.01-0.04464=0.03948>0
\]
(\leanthm{ns.margin}{Frozen.determinant_margin_pos}; Lean derives the hypotheses from these bounds in
\leanthm{lp.detbounds}{exists_kernel_of_det_neg}).

It remains to enclose the $625$ integrals
$\int_B\langle Q\bar\psi_i,F_j\rangle$ with a radius just above $3\cdot10^{-4}$. An
approximate inverse with dyadic entries shows that every matrix $I_m+\ell\Phi$ in the enclosure has a
negative determinant (\leanthm{ns.detneg}{frozen_det_neg_of_ball}); the actual matrix bounds are given in Section~\ref{sec:matrix-cert}.

\paragraph{Perturbation margin.}
For fixed $D,\ell,\Phi$, if both coercivity constants are at least $\gamma>0$ and
$\|I+\Phi\ell\|\le t_G$ with $t_G\ge1$, an additional bounded perturbation
$K:X\to X^*$ with $\|K\|<\gamma/t_G$ preserves both inequalities, with constant
$\gamma-t_G\|K\|$. The compensated inverse persists by a Neumann series, and the
finite determinant is unchanged. In our application, $\gamma=0.03948$ and $t_G=1200$ give
$\|K\|<3.29\cdot10^{-5}$ as a sufficient tolerance. This is a consequence of the
formalized criterion, not a separately formalized perturbation theorem; it concerns the
operator on $X$, not nonlinear stability of the profile.

The coercivity margin explains why we refined the candidate. Since $t_G$ is of order $10^3$ and
$1-M_1$ is about $0.094$, the error $\varepsilon$ must be of order $10^{-5}$.
The error is controlled by the correction radii, and the first inequality of
\eqref{eq:budget} requires $r_0\ge\varepsilon_U/a$, with $a=0.04251$ the coercivity constant of the profile. The additional Gauss--Newton step
reduces the residual by a factor of about $39$ in floating point, leaving the certified margin
needed above. A separate theorem, not used for nonuniqueness, shows that $L^\star$ has an
eigenvalue $\lambda\in(-0.12,-0.105)$, that is, $\mu\in(0.105,0.12)$
(\leanthm{ns.enclosure}{exists_unstable_eigen_mem_Ioo}). The original approximate eigenvalue lies within $10^{-5}$ of $-0.11316$;
the correction bound $|\lambda|<0.00243$ in Theorem~\ref{thm:hwy2} places its exact
eigenvalue in the same interval. We have not established whether the two exact profiles or their eigenvalues coincide.

\section{Certified numerical computation in Lean}\label{sec:numerics}

For the original construction we use the published data of Hou, Wang and Yang\,
\cite{hou2026codeNov}; for the determinant construction we use the refined candidate and
fields of Section~\ref{sec:ns-det}. The existence arguments apply to any data satisfying
their hypotheses, so we certify the numerical bounds rather than repeat the numerical
search. For Theorems~1 and~2 of \cite{hou2025nonuniqueness}, these are (4.65)--(4.87) and
$\Theta^v_s\le33.6$ (p.~46), collected in \leanthm{ns.nov.printed}{NumericalBounds}, except
for (4.73), the general tail bound proved in Section~\ref{sec:ns-compensation}. We prove
that the published data satisfy these inequalities (\leanthm{ns.nov.bounds}{numericalBounds})
and establish the arithmetic of Sections~4.5.2 and~4.5.3 of the original paper for all
inputs satisfying them.

\subsection{From floating-point data to real-valued functions}\label{sec:numerical-data}

The original data consist of \nNSDataWords{} binary64 numbers in \nNSDataTables{} tables
occupying \nNSDataTablesSize{}. Here binary64 is the IEEE~754 double-precision format (also called FP64). A word has one sign bit, eleven exponent bits and fifty-two fraction bits.
If $s$, $b$ and $f$ are the corresponding unsigned integers, a normal number ($1\le b\le2046$)
represents the real number
\[
 (-1)^s(1+f2^{-52})2^{b-1023}
   =(-1)^s(2^{52}+f)2^{b-1075}.
\]
For $b=0$, the value is $(-1)^s f2^{-1074}$, including the two signed zero encodings.
The remaining exponent pattern is reserved for infinities and NaNs. Thus every finite word
represents an exact dyadic rational $a2^e$, with $a,e\in\mathbb Z$. For example, the
binary64 encoding of $5.75$ denotes exactly $23\cdot2^{-2}$. There is no error in this
interpretation of the word. There may, of course, have been rounding in the computation
that produced it. The stored coefficients define a particular mathematical function. For instance, three
binary64 numbers $1$, $1/2$ and $1/8$ could specify
\[
 f(x)=1+\tfrac12\sin x+\tfrac18\cos(2x),\qquad x\in\R.
\]
The function is defined at every real $x$, not just at the solver's evaluation points.
The trigonometric expansions in Section~\ref{sec:ns-profile} have this role. We check
that the original words agree with the integer representations used in our calculations
for more than five million values. The residual of the resulting real function measures
its failure to solve the equation.

\paragraph{Data provenance.}
We recover the basis, normalization, mode ordering, and sign conventions
from the authors' loading code and the descriptors in the data files.
For each array, we record the source file, SHA-256 digest, variable, basis,
normalization, and the equation in which it appears. In particular, the
polar velocity is reconstructed from the radial velocity using the
divergence relation, rather than from the stored polar arrays, and the
pressures in the paper have the opposite sign to those stored. We check
these conventions numerically outside Lean: the eigenvectors on the ball
are orthonormal with respect to the mass matrix to $1.5\cdot10^{-14}$,
and the generalized eigenproblem for the compensation matrix has a
relative residual of at most $6.3\cdot10^{-13}$ ($0.53$ with the opposite
toroidal signs). These checks establish numerical consistency with the
original computation but are not part of the formal proof. 

Finally, for large computations, we represent $x$ by a dyadic centre $a2^{-p}$
and a proved bound $|x-a2^{-p}|\le\epsilon$. At a fixed scale $p$,
addition of centres is exact and the error radii add. Products have
denominator $2^{2p}$, with a separate error bound for rounding upon
rescaling.

\subsection{Numerical proofs: exact checks and interval enclosures}\label{sec:precision}

SymLean's \texttt{cega} tactic (Certified Enclosures, Guarantees, and Approximations)
serves two purposes here. It checks finite certificates by computation, and it also
constructs enclosures of real expressions. These are different proof obligations.

\paragraph{Checking finite certificates.}
Lean has efficient kernel reduction rules for arithmetic on natural numbers of arbitrary size.
Integers are represented using natural numbers, and rationals by an integer numerator
and a positive denominator. For instance, $1/3+1/7<1/2$ reduces to the integer comparison
$20<21$, which the kernel can check by reduction. A theorem relating rational and real
arithmetic then gives the corresponding real inequality. For the large certificates,
we use the same principle: a checker tests inequalities on finite data, and a soundness
theorem proves that passing the test, together with the certified errors of the data,
implies the desired mathematical bound. The tactic checks the decidable test by kernel
reduction and applies this theorem (proof by reflection). The programs that generate
the certificate data need not themselves be trusted.

\paragraph{Enclosing real expressions.}
A bound on $\sin(1)$ or $\sqrt{2}$ cannot in general be decided by evaluating a rational
expression. Instead, we compute an enclosure and prove that it contains the real value.
For example,
\[
 14142^2<2\cdot10^8<14143^2
 \quad\Longrightarrow\quad
 \frac{14142}{10^4}<\sqrt{2}<\frac{14143}{10^4}.
\]
The premise is an integer comparison and the implication uses monotonicity of squaring
on the nonnegative reals. For $\sin$ and $\exp$, rational series approximations and proved
remainder estimates play the same role. The methods based on exact arithmetic in
\href{https://github.com/lean-dojo/SymLean/blob/e3c3c6e4a711911446f1449986ab59d34fb3d60a/CAS/CEGA.lean}{\texttt{CAS.CEGA}}
use rational interval arithmetic, dyadic enclosures at a chosen precision and FloatLib's
interval evaluator\,\cite{floatlib2026}. For example, $x\in[l,u]$ and $y\in[v,w]$ imply
$x+y\in[l+v,u+w]$. The endpoints can be added exactly even though the intervals have
nonzero width. Dyadic enclosures may also round endpoints to a chosen grid, accounting
for the rounding error. The options \texttt{prec}, \texttt{digits} and \texttt{depth}
control working bit precision, the decimal accuracy target and subdivision, respectively. On continuous domains we subdivide into boxes. Higher precision alone does not resolve
interval dependency: evaluating the two factors of $x(1-x)$ independently on $[0,1]$
gives $[0,1]$, rather than the sharp upper bound $1/4$. SymLean uses symbolic derivatives
to sharpen bounds. For a continuously differentiable $f$ on a box $X$ with centre $c$, the mean value theorem gives
\[
 f(X)\subseteq f(c)+\sum_i(X_i-c_i)\,[\partial_i f](X),
\]
where $[\partial_i f](X)$ encloses the range of the derivative. If a partial derivative has
constant sign, extrema in that coordinate can instead be bounded on the two faces of the box.
The \href{https://github.com/lean-dojo/SymLean/blob/e3c3c6e4a711911446f1449986ab59d34fb3d60a/CAS/CEGA/Query.lean}{checked query planner}
can establish the bound $x(1-x)\le1/4$ on $[0,1]$. Each such enclosure comes with a theorem
about the real function, not just a pair of computed endpoints.

\subsection{Choice of arithmetic and comparison with the original code}\label{sec:arithmetic-builds}

\paragraph{Verified floating-point enclosures.}
Instead of keeping arbitrary rational endpoints, we may round them outwards into a
specified floating-point format. For example, on the dyadic grid of multiples of $1/8$,
$[1/3,1/3]$ becomes $[2/8,3/8]$. In binary64, which has $53$ bits of significand precision
for normal numbers, the corresponding enclosure is
\[
 \left[\frac{6004799503160661}{2^{54}},\ \frac{6004799503160662}{2^{54}}\right].
\]
Both contain $1/3$; floating-point spacing depends on the exponent rather than a fixed
grid. At the pinned SymLean commit, the
\href{https://github.com/lean-dojo/SymLean/blob/e3c3c6e4a711911446f1449986ab59d34fb3d60a/CAS/CEGA/FloatQuery.lean}{floating-point query}
uses FloatLib's interval backend (\texttt{cega [use\_floats]}), which computes rational
bounds and rounds the lower endpoint down and the upper endpoint up to finite values
of the chosen format. Enclosures of elementary functions use additional guard bits before
rounding: for binary64 the configuration uses $69$ bits and series degree $47$, and
for binary128 it uses $129$ bits and degree $87$. The rounding operations are implemented
using exact arithmetic and proved to satisfy the corresponding binary rounding semantics.

The choice of binary64 in our experiment is not a restriction of the method. FloatLib
supports binary formats with user-specified significand precision and exponent range,
including binary128 (\texttt{cega (arith := binary128)}); the enclosure method based on exact arithmetic also supports arbitrary working bit precision (\texttt{cega (prec := n)}). In either
case the theorem is unchanged: a proved enclosure $F\in[l_p,u_p]$ establishes $F\le b$
if $u_p\le b$. Higher precision may suffice for a strict bound with a positive margin
and a convergent enclosure scheme; subdivision or sharper approximations may also be
necessary. The certificates need to be checked at the chosen precision.

\paragraph{Verification with binary64 enclosures.}
We use the Lake option \texttt{weak.cega.arithmetic} to select the binary64 backend for
applicable enclosures of real expressions in \texttt{cega}, such as $\pi^2\le9.8697$. This
changes only the enclosure arithmetic used when checking the Lean proofs, not the input
coefficients, the mathematical statements or the large integer and rational certificate
tests (Sections~\ref{sec:residual-cert} and~\ref{sec:matrix-cert}). Separate calls to
FloatLib's \texttt{interval} tactic are unchanged. We ran the entire verification in
both modes, including both constructions, and all certificates passed. The accumulated
user times for just the modules containing the enclosures of real expressions were $103.1$
seconds with the default arithmetic and $101.8$ seconds with binary64, measured on
one machine.

\paragraph{Relation to the Julia verification.}
The original Julia verification is already rigorous: it uses binary64 interval arithmetic\,
\cite{intervalarithmeticjl} and Arb\,\cite{johansson2017arb} for Bessel functions. We follow
its analytic argument but reorganize many computations as exact integer certificates.
The difference is that the soundness of the checkers and their use in the mathematical
argument are proved in Lean, with native evaluation disabled. Table~\ref{tab:arithmetic}
summarizes the distinction.

\begin{table}[tbp]
\centering\footnotesize
\renewcommand{\arraystretch}{1.13}
\begin{tabularx}{\textwidth}{@{}>{\raggedright\arraybackslash}p{0.19\textwidth}*{3}{>{\raggedright\arraybackslash}X}@{}}
\toprule
 & Hou, Wang and Yang (Julia) & Lean, default build & Lean, binary64 enclosures\\
\midrule
Large numerical certificates &
Binary64 interval arithmetic; Arb for Bessel functions; matrix positivity checks by $LDL^{\mathsf T}$ &
Exact integer and rational tests on dyadic data and proved error radii; integer factorizations and principal minors &
Same exact tests\\
\addlinespace
Real-expression enclosures &
Binary64 intervals &
Exact rational or dyadic enclosures &
FloatLib binary64 enclosures with outward rounding (applicable \texttt{cega} calls)\\
\addlinespace
How computations are checked &
Execution of the Julia verification code &
Lean kernel reduction, with proved soundness theorems &
Same kernel; binary64 rounding is verified software arithmetic\\
\bottomrule
\end{tabularx}
\caption{Numerical verification in \cite{hou2025nonuniqueness} (code and data\,\cite{hou2026codeNov})
 and the two Lean configurations. The change of arithmetic affects the CEGA enclosures of real expressions,
 not the large finite certificates.}
\label{tab:arithmetic}
\end{table}

\subsection{Exact integration and residual certificates}\label{sec:residual-cert}

To prove \eqref{eq:epsU}, we express the squared $L^2$ norm of the real residual as a
finite sum and certify its evaluation. For example, let $g(x)=a\cos(2x)$ on $[0,2\pi]$. The trapezoidal rule on the eight
equally spaced points $x_j=2\pi j/8$ gives the exact value
\[
 \int_0^{2\pi}g(x)^2\,\dd x
   =\frac{2\pi}{8}\sum_{j=0}^7g(x_j)^2=\pi a^2.
\]
The equality follows from trigonometric orthogonality; there is no quadrature error.

\paragraph{The integration rule for the profile.}
After the change of variables $(r,\theta)\mapsto(\beta,\theta)$, with
$\beta=\arctan(r/22)$, the weighted components of $E$ are trigonometric polynomials.
The exact integration theorem of Section~\ref{sec:ns-profile} converts the integral of
their squared sum against the angular weight into a finite sum, with the factor $4\pi22^3$
coming from the change of variables and the symmetries. The
\href{https://github.com/lean-dojo/BlowupZoo/blob/\FBCommit/NavierStokes/Nonuniqueness/ExactCert/Residual/Chain.lean}{general form}
of the certificate allows $M$ radial and $L$ angular modes and $N$ and $P$ panels,
respectively, subject to $4M+10<2N$ and $4L+10\le P$ and the stated representation
hypotheses, at compactification scale $22$. For the original data, $M=700$, $L=350$
and $N=P=1410$, giving $1{,}411\times1{,}411$ nodes. There is no quadrature remainder; the errors are those of the node evaluations.

\paragraph{Evaluating the nodes.}
The exact trigonometric coefficients are dyadic, but the values of sine and cosine at a
node need not be. We use dyadic approximations with proved errors. At each node the residual
components are polynomial expressions in $30$ variables: four elementary sine and cosine
values and $26$ factors obtained from the coefficient tables. The respective errors in the
trigonometric values, rounded radial, swirl and pressure coefficients, and rounded polar
coefficients are bounded by $2^{-62}$, $2^{-120}$ and $(M+3)2^{-120}$, the last bound
coming from the stencil defining the polar component. The packed row calculations have error
at most $2^{-153}$. For example, if $|s-\hat s|\le\epsilon$ and
$|c-\hat c|\le\epsilon$, then a linear combination $as+bc$ differs from
$a\hat s+b\hat c$ by at most $(|a|+|b|)\epsilon$. Products are treated similarly,
including the product of the two error terms. In the actual trigonometric calculation in two variables, if $\nu$ bounds the $\ell^1$ norm of a factor table and $\nu_\Delta$ bounds
the perturbation in its coefficients, the node error is bounded by
\[
 \nu(2\cdot2^{-62}+2^{-124})+\nu_\Delta+2^{-153}.
\]
The $\ell^1$ estimates and a polynomial perturbation theorem give a uniform error
$\delta=14\cdot10^{-14}$ for each weighted residual component. The proof of this error
bound is separate from the computation of the approximate node values.

\paragraph{Checking the sum.}
Let $\mathcal Q$ be an upper bound on the weighted sum of squares of the approximate
node components, with the weights of the integration rule on the quarter domain. It is sufficient
to check bounds on the sum row by row, using integers encoding the dyadic data. The
\href{https://github.com/lean-dojo/BlowupZoo/blob/\FBCommit/NavierStokes/Nonuniqueness/ExactCert/Residual/Energy.lean}{residual energy certificate}
uses the triangle inequality for the weighted Euclidean norm to combine this sum with
the error $\delta$:
\[
 \frac{\|E\|_{L^2(\R^3)}^2}{22^3}
 \le4\pi\left(\sqrt{\mathcal Q}+\delta\sqrt{3\pi/2}\right)^2.
\]
The trapezoidal sum of the certified row bounds gives
$\sqrt{\mathcal Q}\le134054/10^{13}$. Substituting this and the error bound above, the
right-hand side is less than $\varepsilon_U^2/22^3$ (approximately
$2.2583\cdot10^{-15}$ against $2.3198\cdot10^{-15}$). The comparison is checked using
rational inequalities in Lean. This proves \eqref{eq:epsU} for the real residual on
$\R^3$. Changing the working grid for the numerical evaluations would require new bounds
on their errors and the sum, but not a new integration theorem.

\subsection{Pointwise and spectral matrix certificates}\label{sec:matrix-cert}

\paragraph{From grid points to the full domain.}
The compensation inequalities in Proposition~\ref{prop:compensation} must hold at every
spatial point and for every vector. We compactify the radial variable and use symmetry
to work on rectangles. To illustrate the cell estimates, suppose $f(x_j)\ge m$ at uniformly spaced
nodes of a one-dimensional grid of spacing $h$, and $|f'|\le K$ throughout the grid domain.
Every point is within $h/2$ of a node, hence $f(x)\ge m-Kh/2$. A positive margin at the
nodes, together with the derivative bound, then proves positivity on the whole domain.
For symmetric matrices the analogous argument can be made with bounds on the variation
of the quadratic form. In the actual proof, integer inequalities at grid vertices, including the
tests of principal minors for the symmetric $3\times3$ matrices, are combined with certified
bounds on derivatives to control the intervening cells. In particular, the
\href{https://github.com/lean-dojo/BlowupZoo/blob/\FBCommit/NavierStokes/Nonuniqueness/ExactCert/Strain/InnerFinal.lean}{strain certificate}
uses rows of cells, tests of stored rows and fourth differences, and bounds on the
corresponding bands. At the boundary of the ball, we use the factorization
$Q(r,\theta)=\cos(\pi r/64)\widehat Q(r,\theta)$ from
\cite[Section~7.4]{hou2025nonuniqueness}. We certify $\widehat Q\succeq0$ on the closed
rectangle. The cosine is nonnegative on $[0,32]$ and $Q=0$ at $r=32$, so no division
at the boundary is needed.

\paragraph{Capturing the large compensation modes.}
The capture estimate of Proposition~\ref{prop:capture} uses the matrix $A$ of the
compensation form in the Stokes basis, whose entries are real integrals enclosed by the
certificates, and the positive definite energy matrix $B_E$ on $V_N$. Let $C$ be the matrix of the retained
approximate eigenvectors and $\bar\Lambda$ the diagonal matrix of their positive
approximate eigenvalues. The certificate proves positive semidefiniteness of
\[
 K_6 B_E-A+(AC)\bar\Lambda^{-1}(AC)^{\mathsf T}.
\]
On $C^{\mathsf T}Au=0$ the final term vanishes, which gives the required bound on the
Rayleigh quotient. The matrix inequality is a statement about a quadratic form for all real vectors,
although it can be checked using finite data. For instance, an exact factorization
$A_0=L_0D_0L_0^{\mathsf T}$ with $D_0$ diagonal and nonnegative implies
$v^{\mathsf T}A_0v\ge0$ for every $v$. If a matrix is only enclosed by numerical data,
one must additionally control the error between the centre and the actual matrix; a
factorization of the centre alone is not sufficient. The even and odd matrices have
dimensions $1257$ and $1260$; we certify the matrix tests by integer factorizations,
with separate bounds on the Gram defects and residuals of the approximate eigenvectors. With $G_E=C^{\mathsf T}B_E C$,
$\|I-G_E\|_F\le1/5000$ in both sectors. The error bound in (4.76) then follows from
finite sums and the comparison involving $\sqrt{1-1/5000}$.

The matrix certificates also determine how many modes lie above the spectral cutoff
$0.45$ for the finite-dimensional generalized eigenproblem $Au=\lambda B_Eu$.
By the max--min principle, it suffices to exhibit an $m$-dimensional space on which
the Rayleigh quotient is at least $0.45$, and to show that every $(m+1)$-dimensional
space contains a nonzero vector with quotient at most $K_6<0.45$. The first condition
comes from the retained vectors; the second follows from the deflated matrix above.
We also obtain lower bounds for the first omitted eigenvalues by adjoining one more
approximate eigenvector and controlling its cross terms with the retained vectors.
Writing $\lambda_j^{\mathrm{even}}$ and $\lambda_j^{\mathrm{odd}}$ for the eigenvalues
in decreasing order in the two finite-dimensional spaces, the formal max--min
inequalities in
\href{https://github.com/lean-dojo/BlowupZoo/blob/\FBCommit/NavierStokes/Nonuniqueness/ExactCert/Capture/Final.lean}{\texttt{Capture.Final}}
give the following spectral information:
\[
\begin{array}{c|c|c}
 & \#\{\lambda_j\ge0.45\} & \text{First omitted eigenvalue}\\ \hline
 \text{even} &18& 7349/16384\le\lambda_{19}^{\mathrm{even}}\le0.449\\
 \text{odd} &25& 7267/16384\le\lambda_{26}^{\mathrm{odd}}\le0.445
\end{array}
\]
These are counts and enclosures for the projected generalized matrix problem, not
counts of unstable eigenvalues of the Navier--Stokes linearization. They justify the
choice of $18$ and $25$ retained directions in the original argument. The proof of the lower bound is also useful independently of these matrices: a positive form on the span of
$C$ with diagonal margin $w_j>0$ remains nonnegative on the span enlarged by $x$ if its
value at $x$ is at least $\rho$ and the cross terms are at most $c_j$, with
$\sum_j c_j^2/w_j\le\rho$. This follows by completing squares in the quadratic form
(the formal lemma also supplies the dimension under its strict positivity hypotheses).
Here $w_j=\bar\lambda_j/100$, $c_j=10^{-4}$ and $\rho=10^{-4}$ suffice. 

\paragraph{The sign of the determinant.}
For the alternative construction we need a different certificate. Proposition~\ref{prop:det}
requires a sign for the determinant of $I_m+\ell\Phi$, whose entries are specified by
real integrals. Rather than directly evaluate a determinant of a matrix of intervals,
we use an approximate inverse and a bound in the Frobenius norm. For the
centre $M_0$ of the $25\times25$ matrix enclosure and its approximate inverse $B$,
\href{https://github.com/lean-dojo/BlowupZoo/blob/\FBCommit/NavierStokes/Nonuniqueness/Eigenvalue/DetNegCheck.lean}{\leanname{det_sign_check}}
checks $\|I-BM_0\|_F\le2\cdot10^{-12}$, $\|B\|_F\le4.211467$, and the fit check
certifies the entrywise radius $e=6.28\cdot10^{-4}$ of the enclosure from the radius of the $625$ integrals of
Section~\ref{sec:ns-det}. Hence every enclosed matrix $M$
satisfies
\[
 \|I-BM\|_F\le\|I-BM_0\|_F+25e\|B\|_F<0.066121<1.
\]
The checker also verifies $B=U'L'$ with dyadic triangular factors, $L'$ unit lower
triangular and $\prod_i U'_{ii}<0$. Thus $\det B<0$. The segment
$I_m+s(BM-I_m)$ is invertible for $0\le s\le1$, so $\det(BM)>0$ and $\det M<0$.
Proposition~\ref{prop:det} and the
coercivity estimates of Section~\ref{sec:ns-det} then yield spectral instability of the
infinite-dimensional operator.

\subsection{Implementation and scale of the computations}

The default build of the original construction contains \nNSCertCalls{} certificate invocations checked in the kernel in \nNSCertModules{} BlowupZoo modules
(Table~\ref{tab:certificates}), of which \nNSCertCega{} use \texttt{cega} and
\nNSCertRest{} use FloatLib's \texttt{interval}. The main cost is in the estimates for the odd finite-rank fields. Python programs generate \nNSDataFiles{}
of certificate inputs (\nNSDataSize{}), and a separate Lean program generates
\nNSLiteralFiles{} binary files of literal data (\nNSLiteralSize{}) for the determinant
construction, some of which are also used in the original proof.

\begin{table}[tbp]
\centering\footnotesize
\begin{tabularx}{\textwidth}{@{}>{\raggedright\arraybackslash}X r r r@{}}
\toprule
Numerical estimates & Computations & Modules & Hours\\
\midrule
Residual of the candidate (Section~\ref{sec:ns-profile}): the rows of the exact rule, (4.65) &
  \nGrpResCalls & \nGrpResModules & \nGrpResHours\\
Residual and bounds of the eigenpair (Section~\ref{sec:ns-exact}): (4.66) to (4.69) &
  \nGrpEigCalls & \nGrpEigModules & \nGrpEigHours\\
Compensation and bounds of $Q$ (Proposition~\ref{prop:compensation}): (4.70) to (4.72) &
  \nGrpCompCalls & \nGrpCompModules & \nGrpCompHours\\
The ball (Proposition~\ref{prop:capture}): matrix of $Q$, norms of the modes, capture, Gram matrices,
  (4.74) to (4.76) & \nGrpBallCalls & \nGrpBallModules & \nGrpBallHours\\
The $18$ even fields (Section~\ref{sec:ns-exact}): their bounds and the map norms, (4.77), (4.79),
  (4.80), (4.83) to (4.86) & \nGrpEvenCalls & \nGrpEvenModules & \nGrpEvenHours\\
The $25$ odd fields (Section~\ref{sec:ns-exact}): (4.78), (4.81), (4.82), (4.87) and $\Theta^v_s$ &
  \nGrpOddCalls & \nGrpOddModules & \nGrpOddHours\\
The arithmetic of Sections~4.5.2 and~4.5.3, (4.88) to (4.110) & \nGrpArithCalls &
  \nGrpArithModules & \nGrpArithHours\\
\midrule
All (with \nNSCertRestNum{} computations in other modules of the certification) & \nNSCertCalls &
  \nGrpAllModules & \nGrpAllHours\\
\bottomrule
\end{tabularx}
\caption{Certified computations for Theorem~\ref{thm:hwy}, counting calls to
\texttt{cega} and \texttt{interval}.
The listed folders contain \nGrpAllModules{} of the \nNSAppModules{}
imported BlowupZoo modules, with computations in \nNSCertModules{} modules.
Hours are accumulated module times; each row is rounded separately from the total. The determinant construction
(Section~\ref{sec:ns-det}) contributes a further \nNSAltCalls{} computations, 21,682 of them
\texttt{decide~+kernel}, in \nNSAltCertModules{} modules, excluded from this table.}
\label{tab:certificates}
\end{table}

\paragraph{Packed arithmetic and batching.}
A straightforward implementation of the finite sums would require many separate
reductions on arrays. To accelerate these computations in the kernel, FloatLib supplies
exact packed arithmetic. For example, two short vectors $(2,3)$ and $(4,5)$ can be encoded
as $2+3B$ and $5+4B$, with $B=100$. The product is
\[
 (2+3B)(5+4B)=10+23B+12B^2.
\]
Since the coefficients are smaller than $B$, the middle base-$B$ digit is exactly their
dot product, $23$. With a sufficiently large power of two as base, the corresponding
operations can be implemented using integer multiplication, shifts and masks. The packed
arithmetic theorems justify such computations; for large array columns, this avoids
reductions of nested \leanname{Array.append} expressions. SymLean also batches finite
propositions into blocks checked in the kernel, which are joined by coverage theorems so that
checking all the blocks proves the full set of inequalities. Neither representation nor
batch size changes the analytic proof.

\paragraph{Trust and build times.}
All certificates in the reported default build are checked in Lean's kernel, with native
evaluation disabled. The \nNSAppModules{} BlowupZoo modules in
the import closure of Theorem~\ref{thm:hwy} take \nNSBuildTime{} in total, including
\nNSCertHours{} hours in certificate modules. These are accumulated module times, including
prior build times for cached modules, not the wall-clock time of a clean build.

\FloatBarrier
\paragraph{Numerical conventions.}
We follow the normalization of \cite[Section~4.5]{hou2025nonuniqueness},
using Lebesgue measure and accounting for the sign convention of the
angular components of the Stokes basis in the original code.
The alternative construction of Section~\ref{sec:ns-det}, based on
the earlier data\,\cite{hou2026code}, uses the same basis with recomputed
eigenvectors and the shifted compensation matrix $A$ corresponding to
$Q\succeq-\frac1{5000}I$. In place of the estimate of Lemma~2 it certifies the Loewner inequality
\[
 \bar\Lambda^{-1}R^{\mathsf T}B_E^{-1}R\,\bar\Lambda^{-1}\preceq\varepsilon_4^2\,C^{\mathsf T}B_EC,
 \qquad R=AC-B_EC\bar\Lambda,
\]
for the residuals $R$ of the approximate eigenvectors, with $B_E$, $C$ and $\bar\Lambda$ as in
Section~\ref{sec:matrix-cert}. It gives the conclusion of Lemma~2 directly: $|\langle f,u\rangle|\le\varepsilon_4\|f\|\|u\|$
in the energy inner product, for $f$ in the span of the approximate eigenvectors and $u\in V_N$ orthogonal to
them in the shifted compensation form (\leanthm{ns.angle}{angle_bound}).
\section{Connections between blowup and nonuniqueness}\label{sec:polymath}

\subsection{Comparing singularity mechanisms}

The exact lifespan of $w'=w^p$, with $p>1$ and $w(0)=w_0>0$, is
$w_0^{1-p}/(p-1)$ (\leanthm{zoo.ode}{PowerODE.blowup}).
For Burgers' equation $u_t+uu_x=0$, take a bounded $C^1$ datum whose
derivative has a negative minimum $m$ at $\xi_0$. Along the
characteristic $x=\xi_0+tu_0(\xi_0)$,
\[
  u_x(t,x)=\frac{m}{1+tm}=-w(t),\qquad
  w'=w^2,\quad w(0)=-m.
\]
The scalar blowup time $-1/m$ is exactly the first shock time of the
characteristic solution. Lean proves this relation in
\leanthm{zoo.burgers}{Burgers.gradient_blowup}, together with
boundedness of the velocity, blowup of its derivative, and failure
of classical continuation beyond the shock time.

For the semilinear heat equation $u_t-\Delta u=u^2$ on a bounded
domain, a related scalar comparison comes from the first Dirichlet
eigenfunction. With a nonnegative eigenfunction $\varphi_1$ normalized
by $\int\varphi_1=1$, the moment $y=\int u\varphi_1$ of a smooth
solution with homogeneous Dirichlet data satisfies
\[
  y'=-\lambda_1y+\int u^2\varphi_1\ge y^2-\lambda_1y.
\]
If $y(0)>\lambda_1$, comparison gives a finite upper bound on the
lifespan. In these three examples, scalar comparison controls the
solution itself, its derivative, and a spatial moment, respectively.
In contrast, the growing mode in similarity time in
Section~\ref{sec:architecture} decays towards the initial time and
gives distinct finite-energy solutions, rather than blowup from
smooth data.

\subsection{Shared analytic and computational foundations}

PDEAtlas covers selected results from every section of
Chapters~2--12 of Evans\,
\cite{evans2010pde,leanpde2026artifact}, alongside fluid mechanics
and functional analysis. Its
\href{https://lean-dojo.github.io/PDEAtlas/}{blueprint} links the
mathematical statements to their Lean declarations. Much of the
analysis developed for the present formalization is independent
of the particular numerical construction. For instance,
Proposition~\ref{prop:det} gives a general criterion for spectral
instability, while the integration and matrix results of
Section~\ref{sec:numerics} apply to other data satisfying their
hypotheses.

These estimates suggest three questions. Can the
Stokes tail estimates be extended to other domains or symmetry
classes? Can the finite-rank determinant criterion be applied to
other unstable profiles? Can sharper integration and matrix
estimates reduce the numerical error budget required to certify
a construction? Formalizing the underlying arguments separately
from their numerical inputs allows us to investigate these
questions without repeating the entire proof. For the forced Navier--Stokes construction of
\cite{openai2026navierstokes},
\href{https://github.com/lean-dojo/BlowupZoo/tree/\FBCommit/NavierStokes/Precision}
{\texttt{NavierStokes/Precision}}
compares the stage-zero waves with the background swirl.
Their relative size in band $n$ is bounded by
$K2^{-hn/2}\max(1,n^2)^d$, where $h>0$ is the exponent of the
construction. For radix $\beta$ and precision $p$, the last
band $k(p)$ reaching the relative threshold $\beta^{-p}/2$
satisfies
\[
  \lim_{p\to\infty}\frac{k(p)}{p}
  =\frac{2\log\beta}{h\log 2}
\]
(\leanthm{zoo.precision}{tendsto_lastReach_div}).
This describes the scales at which the waves reach a given
relative threshold, rather than the error of a numerical simulation.

For a suitable cutoff schedule, the related
\href{https://github.com/lean-dojo/BlowupZoo/tree/\FBCommit/NavierStokes/Robustness}
{\texttt{NavierStokesRobustness}}
development shows that the force for the specified stage fields
is flat at the terminal point, yet has lower bounds
$\sqrt{\nu}\exp(-Cn^2)$ in arbitrarily large bands; every
admissible force for these fields fails to be Gevrey there
(\leanthm{zoo.force}{exists_gapped_flow_force_not_gevrey}).
These results concern the forced construction, and the latter
theorem concerns only the chosen schedule. The
\href{https://lean-dojo.github.io/BlowupZoo/proofs/index.html}{proof graphs}
record the dependencies of the formalized results, while the
\href{https://lean-dojo.github.io/BlowupZoo/open/index.html}{open entries}
collect questions arising from these arguments and results
that remain to be formalized.

We started BlowupZoo to understand such connections between different equations.
The \href{https://lean-dojo.github.io/BlowupZoo/zoo/index.html}{zoo} records the
hypotheses and formalization status of the results, and its
\href{https://lean-dojo.github.io/BlowupZoo/ladder/index.html}{ladder} proceeds
from scalar equations to Euler, Boussinesq and Navier--Stokes, distinguishing
proved results from those conditional on numerical hypotheses. The project is
inspired by the Polymath projects of Gowers and Nielsen\,\cite{gowers2009polymath}
and by Tao's Math~2.0 lecture at Caltech\,\cite{tao2026math2}.

\begingroup
\setstretch{1.10}
\section{Conclusion}\label{sec:conclusion}

We have formalized the computer-assisted proof of nonuniqueness of
suitable Leray--Hopf solutions for the unforced three-dimensional
Navier--Stokes equations in \cite{hou2025nonuniqueness}, following
the original arguments and computations. In the course of the
formalization, we found that the pointwise decay estimate in
Proposition~4 could be replaced by an $L^2$ remainder at infinity
under the other hypotheses of the unstable profile theorem.
We also obtained an explicit divergence-free cutoff for homogeneous
far fields and an alternative proof of spectral instability through
a finite-rank determinant criterion.

The numerical part of the formalization led to several results
of independent interest. Exact integration of the compactified
trigonometric polynomials removes the quadrature remainder from
the residual estimate, while certified matrix inequalities
determine the number of eigenvalues above the finite-dimensional
cutoff. The separation of the analytic estimates from their
numerical verification allows us to work with exact arithmetic
or verified floating-point arithmetic at different precisions.
We have not determined how much precision each estimate requires,
or how this requirement changes with the choice of basis and numerical
approximation. Two questions remain unresolved in this work. Do the exact profiles
obtained from the two constructions coincide? Can the finite-rank
criterion be applied beyond the present symmetry class? We would also like to understand which arguments
are common to the recent proofs of blowup and nonuniqueness
for the Euler and Navier--Stokes equations, and which depend
on the particular construction.

The developments in Sobolev spaces, compactness, fixed-point theorems and
spectral theory are not specific to the numerical construction considered here.
We intend to upstream most of these general-purpose developments to Mathlib.
Some results will need to be generalized or reorganized to fit the existing library.
All four libraries, including PDEAtlas, are open source. In the spirit of the
Polymath projects, we hope other mathematicians will build on these libraries
to formalize further results in partial differential equations and to compare
arguments for singularity formation and nonuniqueness across different equations.

\section*{Declarations}
\paragraph{Disclosure of AI use.}
Claude Code and ChatGPT were used to assist with
Lean formalization, code checking, scripts for generating certificates, manuscript  checking and figure design. The authors carried out
part of the formalization manually, audited the formal statements, ran the computations and are responsible for the entire manuscript
and the formal artifact.

\paragraph{Competing interests.}
T.~Y. Hou and C.~Yang are coauthors of the original result
being formalized~\cite{hou2025nonuniqueness}. T.~Y. Hou and
P.~Song are coauthors of another recent nonuniqueness
construction~\cite{hou2026cascade}.

\paragraph{Acknowledgments.}
We thank Yixuan Wang for making the original code and data
available~\cite{hou2026code,hou2026codeNov}, and the Mathlib
community for developing the library on which this
formalization builds.
\par
\endgroup
\printbibliography
\end{document}